\documentclass[11pt,a4paper]{article}

\usepackage[T1]{fontenc}
\usepackage{lmodern}
\usepackage[hmargin=26mm,top=25mm,bottom=27mm,footskip=12mm]{geometry}
\usepackage{amsmath,amssymb,amsthm}
\usepackage{bm,esint}
\usepackage{microtype}
\usepackage{graphicx}
\usepackage[font=small,labelfont=bf]{caption}
\usepackage[font=footnotesize,labelfont=normalfont]{subfig}
\usepackage{array,booktabs,placeins,needspace}
\usepackage[numbers,sort&compress]{natbib}
\usepackage{xcolor}
\usepackage{hyperref}

\definecolor{linkblue}{HTML}{174974}
\hypersetup{
    colorlinks=true,
    allcolors=linkblue,
    pdfkeywords={error estimates, two-fluid model, finite volume scheme, relative entropy},
    bookmarksdepth=3,
    pdftitle={Error Estimates for a Finite Volume Method for the Compressible Two-Fluid Model with Algebraic Closure},
    pdfauthor={Yang Li, Mária Lukáčová-Medviďová, Changsheng Yu, Ewelina Zatorska}
}
\numberwithin{equation}{section}
\theoremstyle{plain}
\newtheorem{Theorem}{Theorem}[section]
\newtheorem{Lemma}[Theorem]{Lemma}
\newtheorem{Corollary}[Theorem]{Corollary}
\theoremstyle{definition}
\newtheorem{Definition}[Theorem]{Definition}
\newtheorem{Assumption}[Theorem]{Assumption}
\theoremstyle{remark}
\newtheorem{Remark}[Theorem]{Remark}

\newcommand{\tbf}{\textbf}
\newcommand{\be}{\bm{e}}
\newcommand{\vm}{\bm{m}}
\newcommand{\bn}{\bm{n}}
\newcommand{\bu}{\bm{u}}
\newcommand{\bv}{\bm{v}}
\newcommand{\bw}{\bm{w}}
\newcommand{\bI}{\bm{I}}
\newcommand{\bS}{\bm{S}}
\newcommand{\vrho}{\varrho}
\newcommand{\vphi}{\varphi}
\newcommand{\bfphi}{\boldsymbol{\phi}}
\newcommand{\bfvphi}{\boldsymbol{\vphi}}
\newcommand{\bbR}{\mathbb{R}}
\newcommand{\bbT}{\mathbb{T}}
\newcommand{\mcD}{\mathcal{D}}
\newcommand{\mcE}{\mathcal{E}}
\newcommand{\mcQ}{\mathcal{Q}}
\newcommand{\mcT}{\mathcal{T}}
\renewcommand{\div}{\operatorname{div}}
\DeclareMathOperator{\coOp}{co}
\newcommand{\divh}{\div_h}
\newcommand{\nablah}{\nabla_h}
\newcommand{\co}[2]{\coOp\{#1,#2\}}
\newcommand{\dd}{\mathop{}\!\mathrm{d}}
\newcommand{\DD}{\mathop{}\!\mathrm{D}}
\newcommand{\dx}{\dd x}
\newcommand{\dt}{\dd t}
\newcommand{\Dt}{\Delta t}
\newcommand{\Pim}{\Pi_{\mathcal{T}}}
\newcommand{\up}{\mathrm{up}}
\newcommand{\Up}{\mathrm{Up}}
\newcommand{\ch}[1]{\textsf{1}_{ #1 } }
\newcommand{\bracR}[1]{\left( #1 \right)}
\newcommand{\bracC}[1]{ \left\{ #1 \right\}}
\newcommand{\bracS}[1]{\left[ #1 \right]}
\newcommand{\bracB}[1]{\left| #1 \right|}
\newcommand{\bracdB}[1]{\left\| #1 \right\|}
\newcommand{\avs}[1]{\left\{\!\!\left\{ #1\right\}\!\!\right\}}
\newcommand{\jump}[1]{\left[\! \left[ #1 \right] \! \right]}

\newcommand{\f}{\frac}
\newcommand{\softd}{\v{d}}

\allowdisplaybreaks[2]
\title{\textbf{Error Estimates for a Finite Volume Method
    for~the~Compressible Two-Fluid Model with~Algebraic~Closure}}

\author{Yang Li\textsuperscript{1}
    \and M\'aria Luk\'a\v{c}ov\'a-Medvi\v{d}ov\'a\textsuperscript{2,3}
    \and Changsheng Yu\textsuperscript{2,*}
    \and Ewelina Zatorska\textsuperscript{4}}
\date{}

\begin{document}

{\setlength{\tabcolsep}{2pt}\maketitle}
\vspace{-2em}
\begin{center}
    \footnotesize
    \textsuperscript{1}\,School of Mathematical Sciences, Anhui University, Hefei 230601, People's Republic of China\\[2pt]
    \textsuperscript{2}\,Institute of Mathematics, Johannes Gutenberg-University Mainz, Staudingerweg 9, 55128 Mainz, Germany\\[2pt]
    \textsuperscript{3}\,RMU Co-Affiliate, Technical University Darmstadt, Germany\\[2pt]
    \textsuperscript{4}\,Mathematics Institute, University of Warwick, Zeeman Building, Coventry CV4 7AL, United Kingdom\\[7pt]
    Y.L. (\href{mailto:lynjum@163.com}{lynjum@163.com})\qquad
    M.L.-M. (\href{mailto:lukacova@uni-mainz.de}{lukacova@uni-mainz.de})\\[2pt]
    C.Y. (\href{mailto:chayu@uni-mainz.de}{chayu@uni-mainz.de})\qquad
    E.Z. (\href{mailto:Ewelina.Zatorska@warwick.ac.uk}{Ewelina.Zatorska@warwick.ac.uk})\\[7pt]
    \textsuperscript{*}\,Corresponding author. \qquad All authors contributed equally to this work.
\end{center}

\begin{abstract}
In this paper, we study a compressible viscous two-fluid model with algebraic pressure closure. We analyze convergence rates of an upwind-type finite volume method. We prove the stability and consistency of finite volume approximations. Using these results, we show an error estimate between numerical solutions and the strong solution of the two-fluid model.
Our proof relies on a novel relative entropy inequality for the compressible two-fluid model.
Under algebraic pressure equilibrium, the relative internal energy vanishes between states at the same pressure even if their volume fractions differ.
We propose a new discrete relative energy with shifted logarithmic entropies of the two partial masses.
This controls the error in each partial mass even where one phase is absent.
We then derive discrete inequalities for its two parts and conclude the proof by using a discrete Gronwall argument.
We also present two numerical tests for the compressible two-fluid system with algebraic pressure closure on the flat torus $\bbT^2$.


\end{abstract}

\section{Introduction}

	\subsection{Compressible two-fluid model with algebraic closure}\label{S1-BFM}
	Compressible mixture flows arise in many applications in physics, engineering, meteorology, biology, or medicine; see, e.g.,~\cite{AS03,BN,BDGGH18,DP99,G99} and the references therein.
	In this paper, we study the time evolution of immiscible, viscous, compressible fluids.   We assume that the two phases, denoted by  $+$ and $-$, share the common velocity field and are coupled through an algebraic pressure closure. We refer to \cite{Bouchut,Br-vulcano,IsHi} for details on the physical model. In Eulerian coordinates, the governing equations read as
	\begin{subequations}
		\label{E1-BFS}
		\begin{align}
			&\partial_t(\alpha\vrho_+)
			+\div(\alpha\vrho_+\bu)=0,
			\\
			&\partial_t((1-\alpha)\vrho_-)
			+\div((1-\alpha)\vrho_-\bu)=0,
			\\
			&\partial_t\bigl((\alpha\vrho_++(1-\alpha)\vrho_-)\bu\bigr)\notag\\
			&\quad +\div\bigl((\alpha\vrho_++(1-\alpha)\vrho_-)\bu\otimes\bu\bigr)\notag\\
			&\quad +\nabla\bigl(\alpha p_+(\vrho_+)+(1-\alpha)p_-(\vrho_-)\bigr)
			=\div\bS(\nabla\bu), \label{E1-BFS-3}
			\\
			&p_+(\vrho_+)=p_-(\vrho_-).
		\end{align}
	\end{subequations}
	Here, $\alpha=\alpha(t,x)$ denotes the volume fraction of the phase $+$, while $1-\alpha$ is the volume fraction of the phase $-$. We denote by $\vrho_{\pm}=\vrho_{\pm}(t,x)$ the mass densities of the phases $\pm$. We denote the common velocity field by $\bu=\bu(t,x)$. The Newtonian stress tensor is given by
	\begin{equation*}
		\bS(\nabla\bu)
		=
		\mu\bracR{\nabla\bu+(\nabla\bu)^{\rm T}}
		+\lambda\div\bu\,\bI,
		\qquad
		\mu>0,
		\qquad
		2\mu+d\lambda\geq0.
	\end{equation*}
	By algebraic pressure closure, we mean $p_+=p_-$. For simplicity, we assume the isentropic pressure laws for the phases $\pm$
	\begin{equation*}
		p_+(\vrho_+)=\vrho_+^{\gamma^+},
		\qquad
		p_-(\vrho_-)=\vrho_-^{\gamma^-},
		\qquad
		\gamma^\pm>1,
	\end{equation*}
	and define the Helmholtz energies for the phases $\pm$ as
	\begin{equation*}
		H_+(z)=\frac{z^{\gamma^+}}{\gamma^+-1},
		\qquad
		H_-(z)=\frac{z^{\gamma^-}}{\gamma^--1}.
	\end{equation*}

	System \eqref{E1-BFS} is accompanied by boundary and initial conditions. For simplicity of presentation, we prescribe periodic boundary conditions and set the spatial domain to be a $d$-dimensional torus $\bbT^d$, $d =2,3.$
	The
	initial data are prescribed in terms of the partial masses and the total momentum:
	\begin{equation}
		(\alpha\vrho_+)(0)=R_0,
		\qquad
		((1-\alpha)\vrho_-)(0)=Q_0,
		\qquad
		\bigl[(\alpha\vrho_++(1-\alpha)\vrho_-)\bu\bigr](0)=\vm_0.
		\label{E1-ID}
	\end{equation}
	We use the standard convention
	\begin{equation*}
		\bu_0
		=\dfrac{\vm_0}{R_0+Q_0},\qquad \text{when}\,\, R_0+Q_0>0.
	\end{equation*}
	All unknowns and test functions are periodic in the spatial variables.

	Following Bresch et al. \cite{BMZ19}, it is convenient to introduce the conservative variables
	\begin{equation*}
		R=\alpha\vrho_+,
		\qquad
		Q=(1-\alpha)\vrho_-.
	\end{equation*}
	We denote by $\vrho=R+Q$ the total density and its initial value by
	$\vrho_0=R_0+Q_0$.
	For brevity, we set
	$
	\gamma=\frac{\gamma^+}{\gamma^-}.
	$
	Without loss of generality, we assume that $\gamma^+\geq\gamma^-$. Indeed, by symmetry, the same argument applies for $\gamma^+ <\gamma^-$. For every admissible pair $(R,Q)$, the pressure can be written as
	\begin{equation*}
		p(R,Q)=Z(R,Q)^{\gamma^+},
	\end{equation*}
	where $Z=Z(R,Q)\geq R$ is the unique solution of
	\begin{equation}
		Q=\left(1-\frac{R}{Z}\right)Z^\gamma
		=Z^\gamma-RZ^{\gamma-1}.
		\label{E1-IZ}
	\end{equation}
	Indeed, the function
	$Z\mapsto Z^{\gamma-1}(Z-R)$ is strictly increasing on $[R,\infty)$.
	The physical variables are recovered from $(R,Q)$ through
	\begin{equation}
		\alpha=\frac{R}{Z},
		\qquad
		\vrho_+=Z,
		\qquad
		\vrho_-=Z^\gamma,
		\label{E1-RPV}
	\end{equation}
	whenever $R+Z>0$.	Consequently,
	$
	p_+(\vrho_+)=p_-(\vrho_-)=p(R,Q).
	$
	System~\eqref{E1-BFS} can be rewritten as  follows
	\begin{subequations}
		\label{E1-RFS}
		\begin{align}
			\partial_tR+\div(R\bu)&=0,
			\label{E1-RR}
			\\
			\partial_tQ+\div(Q\bu)&=0,
			\label{E1-RQ}
			\\
			\partial_t((R+Q)\bu)
			+\div((R+Q)\bu\otimes\bu)
			-\div\bS(\nabla\bu)
			+\nabla p(R,Q)&=0.
		\end{align}
	\end{subequations}

	Differentiating~\eqref{E1-IZ} gives
	\begin{equation*}
		\partial_R Z
		=
		\frac{1}{\gamma(1-\alpha)+\alpha},
		\qquad
		\partial_Q Z
		=
		\frac{Z^{1-\gamma}}{\gamma(1-\alpha)+\alpha}.
	\end{equation*}
	Since $\alpha=R/Z$, we also have
	\begin{equation*}
		\partial_R\alpha
		=
		\frac{\gamma(1-\alpha)}
		{Z\bracR{\gamma(1-\alpha)+\alpha}},
		\qquad
		\partial_Q\alpha
		=
		-\frac{\alpha}
		{Z^\gamma\bracR{\gamma(1-\alpha)+\alpha}}.
	\end{equation*}
	In particular, on every compact physical set satisfying
	\begin{equation}
		0<\underline\varrho
		\leq
		\vrho_+,\vrho_-
		\leq
		\overline\varrho<\infty,
		\qquad
		0\leq\alpha\leq1,
		\label{E1-CPSP}
	\end{equation}
	the maps $Z(R,Q)$ and $\alpha(R,Q)$, together with all derivatives required
	below, are uniformly bounded.  Applying the material derivative
	$\partial_t+\bu\cdot\nabla$ to~\eqref{E1-RPV} and
	using~\eqref{E1-RR}--\eqref{E1-RQ}, we obtain
	\begin{align}
		\partial_t\alpha+\bu\cdot\nabla\alpha
		+\frac{(\gamma-1)\alpha(1-\alpha)}
		{\gamma(1-\alpha)+\alpha}\div\bu&=0,
		\label{E1-AE}
		\\
		\partial_t\vrho_++\bu\cdot\nabla\vrho_+
		+\frac{\vrho_+}{\gamma(1-\alpha)+\alpha}\div\bu&=0,\notag\\
		\partial_t\vrho_-+\bu\cdot\nabla\vrho_-
		+\frac{\gamma\vrho_-}{\gamma(1-\alpha)+\alpha}\div\bu&=0.\notag
	\end{align}
	The additional nonlinear term in~\eqref{E1-AE} is a characteristic
	feature of the algebraic pressure closure, see \cite{Kapila01}, and plays an essential role in the
	relative energy argument. In the framework of finite-energy weak solutions, we emphasize that the equations for $\alpha,\vrho_+,\vrho_-$ above hold in the sense of distributions; see \cite[Lemma~3.3]{LLPZ26}.

	The mixture Helmholtz energy is defined by
	\begin{align*}
		H(R,Q)
		:=
		\alpha H_+(\vrho_+)+(1-\alpha)H_-(\vrho_-)
		=
		\frac{RZ^{\gamma^+-1}}{\gamma^+-1}
		+
		\frac{QZ^{\gamma^+-\gamma}}{\gamma^--1}.
	\end{align*}
	Its first-order derivatives are
	\begin{equation*}
		\partial_RH(R,Q)
		=
		\frac{\gamma^+}{\gamma^+-1}Z^{\gamma^+-1},
		\qquad
		\partial_QH(R,Q)
		=
		\frac{\gamma^-}{\gamma^--1}Z^{\gamma^+-\gamma},
	\end{equation*}
	and therefore
	\begin{equation}
		R\partial_RH(R,Q)+Q\partial_QH(R,Q)-H(R,Q)=p(R,Q).
		\label{E1-EIH}
	\end{equation}
	Moreover,
	\begin{equation}
		D^2H(R,Q)
		=
		\frac{\gamma^+}
		{\gamma(1-\alpha)+\alpha}
		\begin{pmatrix}
			Z^{\gamma^+-2}
			&
			Z^{\gamma^+-\gamma-1}
			\\
			Z^{\gamma^+-\gamma-1}
			&
			Z^{\gamma^+-2\gamma}
		\end{pmatrix}.
		\label{E1-HME}
	\end{equation}
	Consequently, the mixture Helmholtz energy $H$ is a convex function of $(R,Q)$, but its Hessian has rank one.  More precisely,
	its eigenvalues are
	\begin{equation*}
		0,
		\qquad
		\frac{\gamma^+}{\gamma(1-\alpha)+\alpha}
		\bracR{Z^{\gamma^+-2}+Z^{\gamma^+-2\gamma}}.
	\end{equation*}
	This means that $H$ is not strictly convex in $(R,Q)$. Thus, for fixed pressure, the volume fraction can vary while the relative internal energy vanishes. Lebot~\cite{lebot2026low} controlled the composition with logarithmic entropies of the partial masses in a low-Mach number limit. Vasseur and Zatorska~\cite{VZ26} studied another correction that allowed them  to prove stability of measurable constant-pressure equilibria.

	\subsection{Scientific landscape and the main goals of the paper}

	\subsubsection{Analytical results}
	The compressible two-fluid system \eqref{E1-BFS} has received considerable attention in recent years. It was first derived by Kapila et al.~\cite{Kapila01} as a five-equation model through mechanical-equilibrium reduction of the famous Baer-Nunziato system \cite{BN}. For
	semi-stationary Stokes flows, which means there are no inertial terms in the momentum equation \eqref{E1-BFS-3}, Bresch et al.~\cite{BMZ19} proved the global existence of finite-energy weak solutions. For viscous compressible two-fluid systems with general pressure laws, including the algebraic closure in \eqref{E1-BFS}, Novotn\'{y}
	and Pokorn\'{y} \cite{NM20} established the global existence of finite-energy weak solutions. In the class of
	strong solutions, Piasecki and Zatorska \cite{piasecki2022maximal} proved the local well-posedness for large initial data and global well-posedness for small data. A natural question that arises is whether the model satisfies the so-called weak--strong uniqueness principle. More precisely, whether a finite-energy weak solution coincides with a strong solution, provided they emanate from the same initial data.
	Li and Zatorska \cite{LZ22} obtained a conditional weak--strong uniqueness principle by assuming the boundedness of the two densities. By introducing a suitable relative entropy inequality, Li et al. \cite {LLPZ26} recently extended this result to an unconditional weak--strong uniqueness result. Recently, Li et al.~\cite{LLZ26} justified the low-Mach-number limit and obtained explicit convergence rates for the rescaled two-fluid model. They identified the classical incompressible Navier--Stokes equations as the limiting system for vanishing Mach number. In the absence of viscosity, Li and Zatorska \cite{LiZa} proved the existence of infinitely many weak solutions by convex integration. In the simplified $1$D case, Li et al. \cite{LSZ1} proved the unique existence of global weak solutions and further studied the large-time behavior for large initial data.

	Besides the compressible two-fluid system \eqref{E1-BFS}, many physically relevant two-fluid models have been derived in different contexts. A first important model, related to our two-fluid model, is the fluid-particle model described by \eqref{E1-RFS}
with the pressure law
\begin{align}\label{pre:R1}
	P(R,Q)= R^{\gamma}+Q^{\beta}, \quad  \gamma,\beta \geq 1.
\end{align}
For the two-fluid model \eqref{E1-RFS}, \eqref{pre:R1}, by developing the variable reduction argument, Vasseur et al. \cite{VaWeYu} proved the global existence of finite-energy weak solutions under suitable restrictions on $\gamma$ and $\beta$ with $\gamma > \frac{9}{5}.$
Wen \cite{Wen} later improved this result to $\gamma, \beta \geq \f{9}{5}$.
His result implies, in particular, that the transition to each single-phase flow is possible, and applies also to the algebraic pressure closure discussed above.

We also mention the existence theory for dissipative weak solutions by Li and She~\cite{LiShe}, which yields a global-in-time existence result for all finite-energy initial data and all $\beta,\gamma>1$.

Another  representative example is the liquid-gas model with the pressure law
\[
P(R,Q)=C\bigl(-b(R,Q)+\sqrt{b^2(R,Q)+c(R,Q)}\bigr),
\]
where $b(R,Q)=k_0-R-a_0 Q$,
$c(R,Q)=4k_0a_0Q$
and $k_0,a_0,C$ are positive constants. This two-fluid model
arises naturally in well and pipe liquid-gas two-phase flows. Evje and Karlsen \cite{Evje1} proved the global existence of weak solutions in one dimension. Under suitable smallness assumptions, Yao et al. \cite{YaoZhZhu10} proved the existence of global weak solutions in two dimensions. In the framework of local-in-time strong solutions, Yao et al. \cite{YaoZhu12} justified the low-Mach-number limit and identified the classical incompressible Navier--Stokes equations as the target system.

Next, we recall the so-called one-velocity Baer--Nunziato type system which is used to describe the mixtures of non-interacting compressible fluids~\cite{BN}. A transport equation for the volume fraction $\alpha$ is included as part of the Baer--Nunziato model.
Under suitable structural assumptions, Novotn\'y \cite{Novotny19} proved global existence of finite-energy weak solutions for an initial-boundary value problem for the Baer--Nunziato model. Weak--strong uniqueness was later obtained by Jin and Novotn\'y \cite{JN19}; further existence results under general inflow-outflow boundary conditions and for dissipative turbulent solutions may be found in \cite{JKNN, KKNN}. For a non-isentropic version, Kwon et al. \cite{KNC20} proved weak sequential stability, while Kalousek and Ne\v{c}asov\'{a} \cite{KaNec26} recently established the existence of global weak solutions. In the Baer--Nunziato model, $\alpha$ satisfies a pure transport equation. In a more general system of the aforementioned  Baer--Nunziato model, the volume fraction $\alpha$ satisfies
\begin{align*}
	&\partial_t \alpha+ \bu \cdot \nabla \alpha =\omega(\alpha,R,Q) ,  \qquad
	\omega(\alpha,R,Q)=
	\f{\alpha (1-\alpha)}{\lambda+2\mu }
	\left[
	p_+ \left( \f{R}{\alpha} \right)- p_- \left( \f{Q}{1-\alpha} \right)
	\right]
	\\
	&  p(\alpha,R,Q)=
	\alpha p_+ \left( \f{R}{\alpha} \right)
	+ (1-\alpha) p_- \left( \f{Q}{1-\alpha} \right) .
\end{align*}
Burtea and Zatorska~\cite{BZ26} recently derived this two-fluid system as a three-dimensional weak limit of segregated data solutions to system \eqref{E1-RFS}, \eqref{pre:R1}. Moreover, Chaudhuri et al. \cite{CPZ26} proved the global-in-time existence of dissipative measure-valued solutions and the dissipative measure-valued--strong uniqueness principle.

\subsubsection{Numerical results and aims of this work}
Despite a rich theoretical literature on two-fluid models, rigorous numerical analysis remains rare.  We mention convergence analysis of a finite volume method for the two-fluid model \eqref{E1-RFS}, \eqref{pre:R1} via dissipative weak solutions, cf.~Li and She \cite{LiShe}. Further, using dissipative weak--strong uniqueness, they showed that if a strong solution exists, finite volume solutions converge strongly to the strong solution on its lifespan without analysing convergence rates.

For a single viscous barotropic fluid, continuous relative energy~\cite{FJN12} underlies error estimates. It has been used for the error analysis of a finite element method by Gallou\"et et al.~\cite{GHMN16}, for a finite volume method by  Feireisl et al.~\cite{FLS23} and for the full compressible Euler system by
Luk\'a\v{c}ov\'a-Medvi{\softd}ov\'a et al. \cite{LuShYu22}. For the convergence results to a generalised weak solution of single compressible fluid flows, we refer to Feireisl et al. ~\cite{FLMS19},  \cite{feireisl2021numerical}.

In the simplified one-dimensional case, Bresch et al.~\cite{BBL23} derived the Baer--Nunziato-type system with pressure relaxation from the discrete mesoscopic system and illustrated it with numerical experiments. Moreover, they provided a rigorous justification via homogenization of a system of ODEs; see ~\cite{BH19} and also \cite{BZ26}. The analysis in Bresch et al. \cite{BBL23} builds on the pioneering work of Baer and Nunziato \cite{BN}. The Baer--Nunziato model corresponds to the barotropic and viscous versions of the five-equation model of two-phase flows derived by Allaire et al. \cite{ACK00,ACK02} via numerical simulations.

We also refer to several numerical methods for two compressible barotropic phases in algebraic pressure equilibrium: van Brummelen and Koren~\cite{BK03} constructed a conservative Godunov-type scheme that preserves uniform pressure as a material interface is advected. Grenier et al.~\cite{GVV13} developed a semi-implicit scheme for low-Mach-number free-surface flows and proved stability under a convective CFL condition. Li et al.~\cite{LOT20} introduced a modified finite volume WENO reconstruction that preserves uniform pressure and velocity during advection of an isolated interface in weakly compressible inviscid flow. Further, Thein et al.~\cite{TRD22} derived the inviscid barotropic Kapila model in the limit of instantaneous pressure and velocity relaxation and illustrated this limit numerically for two Riemann problems.

Despite these developments in numerical simulations of two-fluid compressible models, rigorous numerical analysis of convergence and error estimates is not available in the literature in general. Specifically, no rigorous error analysis exists for a numerical method applied to the two-fluid model with algebraic closure \eqref{E1-BFS}.
This paper aims to fill this gap and \emph{provides rigorous error estimates} for the compressible two-fluid model with an algebraic closure relation for pressures. We prove the stability and consistency of finite-volume approximations. We also present a rigorous error analysis and derive error estimates between finite-volume solutions and the strong solution of \eqref{E1-BFS}, provided that the two densities of the strong solution are bounded from above and below away from vacuum.     Our proof relies on an elaborate analysis and a novel relative entropy that includes thermodynamic and Kullback entropies.
In fact, under algebraic pressure equilibrium, the relative internal energy vanishes between states at the same pressure even if their volume fractions differ. Building on the continuous relative entropy analysis in~\cite{LLPZ26,lebot2026low}, we propose a new discrete relative energy with shifted logarithmic entropies of the two partial masses. This controls the error in each partial mass even where one phase is absent.
To our knowledge, this paper is the first in the literature to develop a rigorous numerical error analysis for this mixture model.

The paper is organised as follows. In Section~\ref{Sec2}
we give an overview of the recent theoretical results on the viscous compressible two-fluid model \eqref{E1-BFS} with algebraic closure for pressures  and formulate conditions for
the global-in-time existence of finite-energy weak solutions as well as for the
local-in-time existence of a strong solution. The viscous upwind finite volume method is presented in Section~\ref{Sec:3}. For the rigorous error analysis of any numerical method, the consistency and stability are fundamental. Section~\ref{Sec:4} presents the derivation of a discrete energy balance that yields suitable a priori bounds for a finite volume solution, as well as the consistency of the viscous upwind finite volume method \eqref{E2-FDS}. The main result on the error estimates is presented in Section~\ref{S4-error}. Numerical experiments in Section~\ref{S6-numerics} illustrate the convergence of the viscous upwind finite volume method applied to compressible two-fluid flows.

\section{Weak and strong solutions of the two-fluid model}
\label{Sec2}
\subsection{Finite-energy weak solutions}
\begin{Definition}[Finite-energy weak solution]\label{def1}

	A quadruple $(\alpha,\vrho_-,\vrho_+,\bu)$ is called a finite-energy weak solution of~\eqref{E1-BFS} on $(0,T)\times\bbT^d$ if
	\begin{align*}
		&0\leq\alpha\leq1,
		\qquad
		\vrho_\pm\geq0
		\quad\text{for a.e. }(t,x)\in(0,T)\times\bbT^d,
		\\
		&\vrho_\pm\in L^\infty(0,T;L^1(\bbT^d)),
		\qquad
		\bu\in L^2(0,T;W^{1,2}(\bbT^d;\bbR^d)),
		\\
		&(\alpha\vrho_++(1-\alpha)\vrho_-)|\bu|^2
		\in L^\infty(0,T;L^1(\bbT^d)),
		\\
		&p_+(\vrho_+)=p_-(\vrho_-)
		\in L^1((0,T)\times\bbT^d),
	\end{align*}
	and the following relations hold.
	\begin{itemize}
		\item{ The equations of continuity: for every $\vphi\in C_c^1([0,T)\times\bbT^d)$,
			\begin{align*}
				\int_0^T\int_{\bbT^d}
				\bracR{\alpha\vrho_+\partial_t\vphi
					+\alpha\vrho_+\bu\cdot\nabla\vphi}\,\dx\dt
				+\int_{\bbT^d} R_0\vphi(0)\,\dx&=0,
				\\
				\int_0^T\int_{\bbT^d}
				\bracR{(1-\alpha)\vrho_-\partial_t\vphi
					+(1-\alpha)\vrho_-\bu\cdot\nabla\vphi}\,\dx\dt
				+\int_{\bbT^d} Q_0\vphi(0)\,\dx&=0.
			\end{align*}
		}
		\item{ The balance of momentum: for every
			$\bfvphi\in C_c^1([0,T)\times\bbT^d;\bbR^d)$,
			\begin{align*}
				&\int_0^T\int_{\bbT^d}
				\Big[
				(\alpha\vrho_++(1-\alpha)\vrho_-)\bu\cdot\partial_t\bfvphi\\
				&\qquad +(\alpha\vrho_++(1-\alpha)\vrho_-)\bu\otimes\bu:\nabla\bfvphi
				+p\div\bfvphi
				\Big] \,\dx\dt
				\\
				&\qquad=
				\int_0^T\int_{\bbT^d}
				\bS(\nabla\bu):\nabla\bfvphi\,\dx\dt
				-
				\int_{\bbT^d}\vm_0\cdot\bfvphi(0)\,\dx,
			\end{align*}
			where
			$p=\alpha p_+(\vrho_+)+(1-\alpha)p_-(\vrho_-)$. }
		\item{ The energy inequality: for almost every $\tau\in(0,T)$,
			\begin{align*}
				&\int_{\bbT^d}
				\left[
				\frac12(\alpha\vrho_++(1-\alpha)\vrho_-)|\bu|^2
				+\alpha H_+(\vrho_+)+(1-\alpha)H_-(\vrho_-)
				\right](\tau)\,\dx\\
				&\quad +
				\int_0^\tau\int_{\bbT^d}
				\bS(\nabla\bu):\nabla\bu\,\dx\dt
				\\
				&\quad
				\leq
				\int_{\bbT^d}
				\left[
				\frac12(\alpha\vrho_++(1-\alpha)\vrho_-)|\bu|^2
				+\alpha H_+(\vrho_+)+(1-\alpha)H_-(\vrho_-)
				\right](0)\,\dx.
			\end{align*}
		}
	\end{itemize}
\end{Definition}

Under the algebraic pressure closure, Novotn\'y and Pokorn\'y \cite{NM20} (see Section 5 therein) have shown that the system \eqref{E1-BFS} admits at least one global-in-time finite-energy weak solution. Below we recall the global existence for $\bbT^3$. With slight modifications, the result holds for general $\bbT^d$.
\begin{Theorem}[Global existence of finite-energy weak solutions] \label{t1bi}
	Let $0\leq \underline{a}<\overline{a}<\infty$, $\gamma_{BOG}^\pm= \min\{\frac{2}{3} \gamma^\pm-1,\frac{\gamma^\pm}{2}\}$.
	Let $G :=\gamma^+ + \gamma^+_{BOG}$
	if $\underline{a} =0$ and $G:= \max\{\gamma^+ +\gamma^+_{BOG}, \gamma^- +\gamma^-_{BOG}\}$ if $\underline{a} >0$. Assume
	\begin{equation}\label{gamma}
		0<\gamma^-<\infty,\qquad  \gamma^+\geq \frac{9}{5}, \qquad \overline\Gamma< G,
	\end{equation}
	where
	\begin{align*}
		\overline\Gamma :=
		\left\{\begin{array}{c}
			\max\{\gamma^+ -\frac{\gamma^+} {\gamma^-}+ 1,
			\, \gamma^- +\frac{\gamma^-} {\gamma^+}  -\frac{\gamma^+} {\gamma^-}\}
			\qquad \mbox{if $\underline a=0$} \\
			\max\{\gamma^+ -\frac{\gamma^+} {\gamma^-}+ 1,
			\gamma^-
			+\frac{\gamma^-} {\gamma^+} -1
			\} \qquad \mbox{if $\underline a>0$}
		\end{array}
		\right\}.
	\end{align*}
	Suppose that
	\begin{align}
		& 0\leq \alpha _0\leq 1, \qquad
		\underline{a} \alpha_0
		\varrho_{+,0}\leq (1-\alpha _0)\varrho_{-,0} \leq \overline a \alpha _0
		\varrho_{+,0}, \qquad
		p_+(\varrho_{+,0})=p_-(\varrho_{-,0}),
		\label{Thm_NP} \\
		& \varrho_{+,0}\in L^{\gamma^+}(\bbT^3),\qquad
		\frac{ | \vm_0|^2}{\alpha _0
			\varrho_{+,0}+(1-\alpha _0)\varrho_{-,0}}\in L^1(\bbT^3). \nonumber
	\end{align}

	Then problem \eqref{E1-BFS} admits at least one finite-energy weak solution in the sense of Definition \ref{def1}. Moreover, $\alpha \varrho_+$ belongs to the space $C_{\rm{ weak} }([0,T]; L^{\gamma^+} (\bbT^3))$ and $(1- \alpha )\varrho_-$ belongs to the space $C_{\rm{ weak} }([0,T]; L^{q_{\gamma^+,\gamma^-}} (\bbT^3))$\footnote{Here, the notation is $q_{\theta_1,\theta_2}=\theta_1$ if $\theta_2<\theta_1$ and $q_{\theta_1,\theta_2}=\theta_2$ if $\theta_2 \geq \theta_1$.},
	the vector field $(\alpha \varrho_+ + (1- \alpha )\varrho_-)\bu$ belongs to $C_{\rm{ weak} }([0,T]; L^r(\bbT^3;\mathbb{R}^3))$ for some $r>1$, and $p_\pm(\varrho_\pm) \in L^r((0,T)\times \bbT^3)$ for some $r>1$.
\end{Theorem}

\subsection{Local-in-time strong solutions}
\label{S1-strong-solutions}

We recall the local well-posedness result of
Piasecki and Zatorska in its original bounded-domain setting; see
\cite{piasecki2022maximal}.
Let \(\Omega\subset\bbR^3\) be a uniformly
\(C^2\) domain, and consider the reformulated system
\eqref{E1-RFS} subject to the no-slip boundary condition
\[
\bu\big|_{\partial\Omega}=0.
\]

Let \(2<p<\infty\), \(3<q<\infty\) such that
\[
\frac{2}{p}+\frac{3}{q}<1.
\]
For \(T>0\), we define
\begin{align*}
	\bracdB{(g,h,\mathbf F)}_{\mathcal X(T)}
	:=
	\bracdB{\mathbf F}_{L^p(0,T;W^{2,q}(\Omega))}
	+
	\bracdB{\partial_t\mathbf F}_{L^p(0,T;L^q(\Omega))}
	+
	\bracdB{(g,h)}_{W^{1,p}(0,T;W^{1,q}(\Omega))}.
\end{align*}

\begin{Theorem}[Local well-posedness of strong solutions]
	\label{T1-LSS}
	Assume that
	\[
	R_0,Q_0\in W^{1,q}(\Omega),
	\qquad
	R_0\geq0,\quad Q_0\geq0,
	\qquad
	R_0+Q_0\geq\kappa
	\]
	for some \(\kappa>0\), and that
	\[
	\bu_0\in B^{2-2/p}_{q,p}(\Omega;\bbR^3),
	\qquad
	\bu_0\big|_{\partial\Omega}=0.
	\]
	Then, for any \(L>0\), there exists \(T>0\) such that, if
	\[
	\bracdB{\nabla_xR_0}_{L^q(\Omega)}
	+
	\bracdB{\nabla_xQ_0}_{L^q(\Omega)}
	+
	\bracdB{\bu_0}_{B^{2-2/p}_{q,p}(\Omega)}
	\leq L,
	\]
	the reformulated system \eqref{E1-RFS}, supplemented with
	\[
	R(0)=R_0,\qquad
	Q(0)=Q_0,\qquad
	\bu(0)=\bu_0,
	\qquad
	\bu\big|_{\partial\Omega}=0,
	\]
	and the algebraic relation \eqref{E1-IZ}, admits a unique solution
	\((R,Q,\bu)\) on \((0,T)\) satisfying
	\[
	\bracdB{(R,Q,\bu)}_{\mathcal X(T)}
	\leq C_L,
	\qquad
	\int_0^T
	\bracdB{\nabla_x\bu(t)}_{L^\infty(\Omega)}
	\,dt
	\leq\delta,
	\]
	where \(\delta>0\) is a sufficiently small constant.
\end{Theorem}
We stress that, with slight modifications, Theorem \ref{T1-LSS} holds for $\bbT^d$.

\begin{Assumption}[Strong reference state]
	\label{A1-SRS}
	Throughout the error analysis, \((R,Q,\bu)\) denotes a
	classical solution of~\eqref{E1-RFS} on $[0,T]\times\bbT^d$.
	Its physical variables, defined by
	\eqref{E1-RPV}, satisfy
	\begin{equation*}
		0<\underline\varrho
		\leq
		\vrho_+,\vrho_-
		\leq
		\overline\varrho<\infty,
		\qquad
		0\leq\alpha\leq1
		\quad\text{on }[0,T]\times\bbT^d,
	\end{equation*}
	and
	\begin{equation*}
		R,Q\in C^3([0,T]\times\bbT^d),
		\qquad
		\bu\in C^3([0,T]\times\bbT^d;\bbR^d).
	\end{equation*}
	Consequently, $Z(R,Q)$, $p(R,Q)$, $H(R,Q)$, $\alpha(R,Q)$, and all their
	derivatives occurring in the consistency and relative energy estimates are
	uniformly bounded on the range of the reference solution.
\end{Assumption}

\section{Viscous upwind finite volume method}
\label{Sec:3}

In this section, we describe a viscous finite volume method in order to approximate the compressible two-fluid model in \eqref{E1-RFS}.

\subsection{Preliminaries}
\label{S2-SD}
In this section, we introduce suitable notation, discrete operators and recall some projection estimates.
Let $\mcT$ be a rectangular mesh consisting of mesh cells $\mathcal{K}_\ell$ approximating the computational domain
$\bbT^d$
\begin{equation*}
	\bbT^d=\bigcup_{\ell = 1}^L K_\ell.
\end{equation*}
For $i=1,\ldots,d$, let $h_i$ denote the mesh width in the direction of the
standard basis vector $\be_i$. We set
\begin{equation*}
	h=\max_{1\leq i\leq d}h_i.
\end{equation*}

Let $\mcE$ the set of all mesh faces (edges for $d=2$) and let $\mcE_i$ be the subset
of faces orthogonal to $\be_i$.  For $K\in\mcT$, let $\mcE(K)$ be the set of
faces of $K$ and set $\mcE_i(K)=\mcE(K)\cap\mcE_i$.  Since opposite boundary
faces are identified periodically, every face has two adjacent cells.  If $\sigma \in \mathcal{E}$ is shared by $K$ and $L$, we write
$\sigma=K|L$.  We choose once and for all an orientation of each face and
write $\sigma=\overrightarrow{K|L}$ when the corresponding unit normal
$\bn_\sigma$ points from $K$ to $L$.  For $\sigma\in\mcE_i$ we
choose this orientation so that $\bn_\sigma=\be_i$; hence the
directional difference below approximates $\partial_{x_i}$.  For
$\sigma=\overrightarrow{K|L}\in\mcE_i$, the  distance between the
cell centers is
\begin{equation*}
	d_\sigma=\operatorname{dist}_{\bbT^d}(x_K,x_L)=h_i.
\end{equation*}
When a face $\sigma \in \partial K$, its outward unit normal is
denoted by $\bn_{\sigma,K}$.
We assume that the mesh is quasi-uniform; in particular,
\begin{equation*}
	|K|\approx h^d,
	\qquad
	|\sigma|\approx h^{d-1},
	\qquad \mbox{ for any }
	K\in\mcT,
	\quad
	\sigma\in\mcE,
\end{equation*}
with constants independent of $h$.

For a scalar function $v$ that is smooth inside each cell, the traces on $\sigma =\overrightarrow{K|L}$ are denoted by
\begin{equation*}
	v^{\rm in}|_\sigma=v|_K,
	\qquad
	v^{\rm out}|_\sigma=v|_L.
\end{equation*}
We define the average and jump by
\begin{equation*}
	\avs{v}_\sigma
	=\frac12\bracR{v^{\rm in}+v^{\rm out}},
	\qquad
	\jump{v}_\sigma
	=v^{\rm out}-v^{\rm in}.
\end{equation*}
The same notation is used componentwise for vector- and matrix-valued
functions.
With each face $\sigma=K|L$ a dual cell $D_\sigma$ is associated
\begin{equation*}
	D_\sigma=D_{\sigma,K}\cup D_{\sigma,L},
\end{equation*}
where $D_{\sigma,K}$ and $D_{\sigma,L}$ are the two half-cells of $K$ and $L$, respectively, adjacent to
$\sigma$.  For each $i$, the family
$\mcD_i=\bracC{D_\sigma}_{\sigma\in\mcE_i}$ is a partition of $\bbT^d$, and
\begin{equation*}
	|D_\sigma|=d_\sigma|\sigma|.
\end{equation*}

The scalar finite volume space is
\begin{equation*}
	\mcQ_h
	=
	\bracC{v_h=\sum_{K\in\mcT}v_K\ch{K}\;\mid\; v_K\in\bbR}.
\end{equation*}
The same symbol is used componentwise for vector-valued functions.  The cell-average projection
$\Pim:L^1(\bbT^d)\to\mcQ_h$ is defined by
\begin{equation*}
	\Pim v
	=
	\sum_{K\in\mcT}
	\left(
	\frac{1}{|K|}\int_Kv\,\dx
	\right)\ch{K}.
\end{equation*}

For $\bv_h\in\mcQ_h^d$, the discrete divergence is the cellwise constant
function
\begin{equation*}
	\divh\bv_h
	=
	\sum_{K\in\mcT}(\divh\bv_h)_K\ch{K},
	\qquad
	(\divh\bv_h)_K
	=
	\frac{1}{|K|}
	\sum_{\sigma\in\mcE(K)}
	|\sigma|\avs{\bv_h}_\sigma\cdot\bn_{\sigma,K}.
\end{equation*}
For $r_h\in\mcQ_h$ and
$\sigma=\overrightarrow{K|L}\in\mcE_i$, we define the directional difference
on $D_\sigma$ by
\begin{equation*}
	\left.\eth_{\mcE}^{(i)}r_h\right|_{D_\sigma}
	=
	\frac{r_L-r_K}{d_\sigma}
	=
	\frac{\jump{r_h}_\sigma}{d_\sigma}
\end{equation*}
and the discrete gradient as follows
\begin{equation*}
	\nabla_{\mcE}r_h
	=
	\bracR{\eth_{\mcE}^{(1)}r_h,\ldots,\eth_{\mcE}^{(d)}r_h}.
\end{equation*}
For $\bv_h\in\mcQ_h^d$, $\nabla_{\mcE}\bv_h$ is defined
componentwise.  In particular,
\begin{equation}
	\bracdB{\nabla_{\mcE}\bv_h}_{L^2(\bbT^d)}^2
	=
	\sum_{\sigma\in\mcE}
	\int_\sigma
	\frac{\bracB{\jump{\bv_h}_\sigma}^2}{d_\sigma}
	\,\dd S_x.
	\label{E2-DGJI}
\end{equation}

The form of the discrete viscous operator is motivated by the following identity
\begin{align}
	\int_{\bbT^d}\bS(\nabla\bv):\nabla\bw\,\dx
	&=
	\mu\int_{\bbT^d}\nabla\bv:\nabla\bw\,\dx
	+
	(\lambda+\mu)
	\int_{\bbT^d}\div\bv\,\div\bw\,\dx,
	\label{E2-PVI-1}
\end{align}
valid for $\bv,\bw\in W^{1,2}(\bbT^d;\bbR^d)$.  Accordingly, the
discrete viscous form is obtained by replacing $\nabla$ and $\div$ in the
right-hand side of \eqref{E2-PVI-1} by
$\nabla_{\mcE}$ and $\divh$, respectively,
\begin{align}
	\int_{\bbT^d}\bS(\nabla_\mathcal{E} \bv_h):\nabla_\mathcal{E}\bw_h\,\dx
	&=
	\mu\int_{\bbT^d}\nabla_\mathcal{E}\bv_h:\nabla_\mathcal{E}\bw_h\,\dx
	+
	(\lambda+\mu)
	\int_{\bbT^d}\div_h\bv_h\,\div_h\bw_h\,\dx.
	\label{E2-PVI}
\end{align}

We collect here the discrete identities and estimates used below.
In addition to $\nabla_{\mcE}$, we will also use the centered cell gradient and
the discrete Laplacian, defined componentwise by
\begin{equation}
	\begin{aligned}
		(\nablah\phi_h)_K
		&=\sum_{i=1}^d
		\frac{(\phi_h)_{K+h_i\be_i}-(\phi_h)_{K-h_i\be_i}}{2h_i}\be_i,\\
		(\Delta_h\phi_h)_K
		&=\sum_{i=1}^d
		\frac{(\phi_h)_{K+h_i\be_i}-2(\phi_h)_K
			+(\phi_h)_{K-h_i\be_i}}{h_i^2},
		\qquad \phi_h\in\mcQ_h.
	\end{aligned}
	\label{E2-centered-operators}
\end{equation}
For
$r_h,\phi_h\in\mcQ_h$ and $\bv_h,\boldsymbol\psi_h\in\mcQ_h^d$,
discrete integration by parts hold, see, e.g., \cite{feireisl2021numerical}
\begin{align}
	\int_{\bbT^d}\bv_h\cdot\nablah r_h\,\dx
	&=-\int_{\bbT^d}r_h\divh\bv_h\,\dx,
	\label{E2-ibp-gradient}\\
	\int_{\bbT^d}\phi_h\Delta_h r_h\,\dx
	&=-\int_{\bbT^d}\nabla_{\mcE}\phi_h\cdot\nabla_{\mcE}r_h\,\dx,
	\label{E2-ibp-laplace}\\
	\int_{\bbT^d}\bv_h\cdot\nablah\divh\boldsymbol\psi_h\,\dx
	&=-\int_{\bbT^d}\divh\bv_h\divh\boldsymbol\psi_h\,\dx.
	\label{E2-ibp-divergence}
\end{align}
The second identity also applies componentwise to vector fields.
For $1\leq p\leq\infty$, the cell-average projection is estimated as follows
\begin{equation}
	\|\Pim\phi\|_{L^p}\leq\|\phi\|_{L^p},\qquad \phi\in L^p(\bbT^d).
	\label{E2-projection-stability}
\end{equation}
For smooth $\phi$ and $\boldsymbol\psi$,
the following approximation estimates hold, cf.~\cite{feireisl2021numerical}.
\begin{align}
	\|\phi-\Pim\phi\|_{L^p}
	&\leq Ch\|\phi\|_{C^1},
	\label{E2-projection-error}\\
	|\jump{\Pim\phi}_\sigma|
	&\leq Ch\|\phi\|_{C^1},\qquad \sigma\in\mcE,
	\label{E2-projection-jump}\\
	\|\nabla\phi-\nabla_{\mcE}\Pim\phi\|_{L^p}
	+\|\nabla\phi-\nablah\Pim\phi\|_{L^p}
	&\leq Ch\|\phi\|_{C^2},
	\label{E2-gradient-consistency}\\
	\|\Pim(\div\boldsymbol\psi)-\divh(\Pim\boldsymbol\psi)\|_{L^p}
	&\leq\|\div\boldsymbol\psi-\divh(\Pim\boldsymbol\psi)\|_{L^p}
	\leq Ch\|\boldsymbol\psi\|_{C^2},
	\label{E2-divergence-consistency}\\
	\|\Delta\phi-\Delta_h\Pim\phi\|_{L^p}
	&\leq Ch\|\phi\|_{C^3}.
	\label{E2-laplace-consistency}
\end{align}

We also use the discrete divergence and Sobolev bounds
\begin{align}
	\|\divh\bv_h\|_{L^2}
	&\leq\sqrt d\|\nabla_{\mcE}\bv_h\|_{L^2},
	\label{E2-divergence-bound}\\
	\|\bv_h\|_{L^6}
	&\leq C\bigl(\|\bv_h\|_{L^2}+\|\nabla_{\mcE}\bv_h\|_{L^2}\bigr),
	\qquad d\in\{2,3\},
	\label{E2-discrete-sobolev}
\end{align}
for $\bv_h\in\mcQ_h^d$.
With the uniform mesh, we have
\begin{equation}
	\sum_{\sigma\in\mcE}\int_\sigma|\avs{\bv_h}_\sigma|^p\,\dd S_x
	\leq Ch^{-1}\|\bv_h\|_{L^p}^p,
	\qquad 1\leq p<\infty.
	\label{E2-face-average-bound}
\end{equation}
Applying \eqref{E2-divergence-bound} to
$\bv_h-\Pim\boldsymbol\psi$ and using
\eqref{E2-gradient-consistency}--\eqref{E2-divergence-consistency} gives
\begin{equation}
	\|\divh\bv_h-\div\boldsymbol\psi\|_{L^2}
	\leq\sqrt d\|\nabla_{\mcE}\bv_h-\nabla\boldsymbol\psi\|_{L^2}
	+Ch\|\boldsymbol\psi\|_{C^2}.
	\label{E2-divergence-error}
\end{equation}
Moreover, let $\phi\in C^2(\bbT^d)$ and $\bv_h\in\mcQ_h^d$.
Applying \eqref{E2-ibp-gradient} to $\Pim\phi\in\mcQ_h$ and using
\eqref{E2-gradient-consistency} yields
\begin{equation}
	\begin{aligned}
		\left|\int_{\bbT^d}
		\bigl(\bv_h\cdot\nabla\phi+\phi\divh\bv_h\bigr)\,\dx\right|
		&=\left|\int_{\bbT^d}
		\bigl(\bv_h\cdot\nabla\phi+(\Pim\phi)\divh\bv_h\bigr)\,\dx\right|\\
		&=\left|\int_{\bbT^d}\bv_h\cdot
		\bigl(\nabla\phi-\nablah\Pim\phi\bigr)\,\dx\right| \leq Ch\|\bv_h\|_{L^2}\|\phi\|_{C^2}.
	\end{aligned}
	\label{E2-ibp-defect}
\end{equation}

\subsection{Numerical fluxes and time discretization}

For $r_h\in\mcQ_h$ and $\bu_h\in\mcQ_h^d$, the upwind part of
the numerical flux on  $\sigma \in \mathcal{E}$ is defined as
\begin{equation*}
	\Up[r_h,\bu_h]_\sigma
	=
	\avs{r_h}_\sigma
	\avs{\bu_h}_\sigma\cdot\bn_\sigma
	-
	\frac12
	\bracB{\avs{\bu_h}_\sigma\cdot\bn_\sigma}
	\jump{r_h}_\sigma.
\end{equation*}
The viscous upwind numerical flux reads
\begin{equation}
	F_h^{\up}[r_h,\bu_h]_\sigma
	=
	\Up[r_h,\bu_h]_\sigma
	-
	h^\theta\jump{r_h}_\sigma, \ \theta > 0.
	\label{E2-VUF}
\end{equation}
Equivalently,
\begin{equation*}
	F_h^{\up}[r_h,\bu_h]_\sigma
	=
	\bracS{\avs{\bu_h}_\sigma\cdot\bn_\sigma}^{+}
	r_h^{\rm in}
	+
	\bracS{\avs{\bu_h}_\sigma\cdot\bn_\sigma}^{-}
	r_h^{\rm out}
	-
	h^\theta\jump{r_h}_\sigma,
\end{equation*}
where $a^+=\max\{a,0\}$ and $a^-=\min\{a,0\}$.  For a vector-valued
quantity $r_h\bv_h$, the flux
$\mathbf F_h^{\up}[r_h\bv_h,\bu_h]$ is defined componentwise.  The flux is
conservative in the sense that reversing the orientation of $\sigma$ changes
its sign.
The associated discrete divergence, including the artificial diffusion,
is defined cellwise by
\[
\bigl(\divh^{\up}[r_h,\bu_h]\bigr)_K
:=\frac1{|K|}\sum_{\sigma\in\mcE(K)}|\sigma|\,
F_h^{\up}[r_h,\bu_h]_\sigma
(\bn_\sigma\cdot\bn_{\sigma,K}).
\]

Let
\begin{equation*}
	t^k=k\Dt,
	\qquad
	k=0,\ldots,N_T,
	\qquad
	N_T\Dt=T,
	\qquad
	\Dt = \mathcal{O}(h).
\end{equation*}
For a sequence $\{v_h^k\}_{k=0}^{N_T}$, the backward difference quotient is
\begin{equation*}
	\DD_t v_h^k
	=
	\frac{v_h^k-v_h^{k-1}}{\Dt},
	\qquad
	k=1,\ldots,N_T.
\end{equation*}
We use the piecewise constant temporal extension
\begin{equation}
	v_h(t,\cdot)=v_h^k,
	\qquad
	t\in(t^{k-1},t^k],
	\qquad
	k=1,\ldots,N_T,
	\label{E2-PCTE}
\end{equation}
and set $v_h(0,\cdot)=v_h^0$.  This right-endpoint convention matches
the fully implicit numerical approximations  and is used for
$R_h,Q_h,\bu_h$ and all quantities obtained from them at $t^k$, $k=1, \dots, N_T.$

\subsection{Discrete scheme}

The numerical solutions at time $t^k$ are
\begin{equation*}
	R_h^k,Q_h^k\in\mcQ_h,
	\qquad
	\bu_h^k\in\mcQ_h^d.
\end{equation*}
Their initial values are defined from the data in \eqref{E1-ID} by
\begin{equation*}
	R_h^0=\Pim R_0,
	\qquad
	Q_h^0=\Pim Q_0,
	\qquad
	\vm_h^0=\Pim\vm_0,
	\qquad
	\bu_h^0
	=\dfrac{\vm_h^0}{R_h^0+Q_h^0}.
\end{equation*}
For every $k=1,\dots, N_T$, we set $\vrho_h^k=R_h^k+Q_h^k$ and recover the discrete physical
variables cellwise by
\begin{equation*}
	Z_h^k=Z(R_h^k,Q_h^k),
	\quad
	\alpha_h^k=\frac{R_h^k}{Z_h^k},
	\quad
	\vrho_{+,h}^k=Z_h^k,
	\quad
	\vrho_{-,h}^k=(Z_h^k)^\gamma,
	\quad
	p_h^k=p(R_h^k,Q_h^k).
\end{equation*}

Given
$(R_h^{k-1},Q_h^{k-1},\bu_h^{k-1})$, we look for a  numerical solution
$(R_h^k,Q_h^k,\bu_h^k)$ satisfying
\begin{subequations}
	\label{E2-FDS}
	\begin{align}
		&\int_{\bbT^d}\DD_tR_h^k\,\phi_h\,\dx
		-
		\sum_{\sigma\in\mcE}
		\int_\sigma
		F_h^{\up}[R_h^k,\bu_h^k]_\sigma
		\jump{\phi_h}_\sigma
		\,\dd S_x
		=0,
		\label{E2-DRE}
		\\
		&\int_{\bbT^d}\DD_tQ_h^k\,\phi_h\,\dx
		-
		\sum_{\sigma\in\mcE}
		\int_\sigma
		F_h^{\up}[Q_h^k,\bu_h^k]_\sigma
		\jump{\phi_h}_\sigma
		\,\dd S_x
		=0,
		\label{E2-DQE}
		\\
		&\int_{\bbT^d}
		\DD_t\bracR{(R_h^k+Q_h^k)\bu_h^k}
		\cdot\bfphi_h\,\dx\notag\\
		&\quad -
		\sum_{\sigma\in\mcE}
		\int_\sigma
		\left(
		\mathbf F_h^{\up}[R_h^k\bu_h^k,\bu_h^k]_\sigma
		+
		\mathbf F_h^{\up}[Q_h^k\bu_h^k,\bu_h^k]_\sigma
		\right)
		\cdot\jump{\bfphi_h}_\sigma
		\,\dd S_x
		\nonumber\\
		&-
		\sum_{\sigma\in\mcE}
		\int_\sigma
		\avs{p_h^k}_\sigma\bn_\sigma
		\cdot\jump{\bfphi_h}_\sigma
		\,\dd S_x\notag\\
		&\quad +
		\mu\int_{\bbT^d}
		\nabla_{\mcE}\bu_h^k:\nabla_{\mcE}\bfphi_h\,\dx
		+
		(\lambda+\mu)
		\int_{\bbT^d}
		\divh\bu_h^k\,\divh\bfphi_h\,\dx
		=0.
	\end{align}
\end{subequations}
Here, $\phi_h\in\mcQ_h$ and $\bfphi_h\in\mcQ_h^d$ are arbitrary test functions.

The numerical solutions generated by viscous upwind finite volume scheme
\eqref{E2-FDS} enjoy the following properties:
\begin{enumerate}
	\item \tbf{Conservation of the partial masses.}
	Taking $\phi_h\equiv 1$ in
	\eqref{E2-DRE} and
	\eqref{E2-DQE}, respectively, yields
	\begin{equation*}
		\int_{\bbT^d} R_h^k\,\dx
		=
		\int_{\bbT^d} R_h^0\,\dx,
		\qquad
		\int_{\bbT^d} Q_h^k\,\dx
		=
		\int_{\bbT^d} Q_h^0\,\dx,
		\qquad
		k=1,\ldots,N_T.
	\end{equation*}

	\item \tbf{Existence of a numerical solution.}
	For every $k=1,\ldots,N_T$, given
	$(R_h^{k-1},\allowbreak Q_h^{k-1},\allowbreak \bu_h^{k-1})$, the discrete
	problem \eqref{E2-FDS} admits a solution
	$(R_h^k,Q_h^k,\bu_h^k)$.

	\item \tbf{Positivity of the partial densities.}
	If $R_h^{k-1}>0$ and $Q_h^{k-1}>0$, then every solution $\bracR{R_h^k,Q_h^k,\bu_h^k}$ satisfies $R_h^k>0$ and $Q_h^k>0$ for $k=1,\ldots,N_T$.
\end{enumerate}
In fact, the existence result stated in the second item can be obtained by a fixed-point argument, whereas the positivity property in the third item follows from the renormalized continuity equation established in the next section. We refer to \cite{feireisl2021numerical} for further details.

In what follows, we formulate a discrete analogue of Assumption~\ref{A1-SRS} and assume uniform boundedness of discrete densities  with respect to $h \searrow 0.$

\begin{Assumption}[Uniform bounds]
	\label{A2-UPS}
	There exist constants $0<\underline c\leq\overline c<\infty$,
	independent of $h$ and $\Dt$, such that
	\begin{equation}
		\underline c\leq\vrho_{+,h}\leq\overline c,
		\qquad
		\underline c\leq\vrho_{-,h}\leq\overline c,
		\qquad
		0\leq\alpha_h\leq1.
		\label{E2-USA}
	\end{equation}
\end{Assumption}

By~\eqref{E2-USA}, numerical densities $\varrho_{\pm,h}$ and volume fractions $\alpha_h$ lie in
the compact set described by~\eqref{E1-CPSP}. The total density is a convex
combination of the two phase densities; thus we also have
\begin{equation*}
	R_h+Q_h=\alpha_h\vrho_{+,h}+(1-\alpha_h)\vrho_{-,h}
	\geq\alpha_h\underline c+(1-\alpha_h)\underline c=\underline c>0.
\end{equation*}

\section{Stability and consistency}
\label{Sec:4}

This section establishes two structural properties of the discrete
scheme that will be used in the error analysis.  We first derive a renormalized
form of the discrete continuity equations and combine it with the momentum
equation to obtain a discrete energy balance equation.  The resulting a priori
estimates are used afterwards to show consistency of the viscous upwind finite volume scheme \eqref{E2-FDS}
of the compressible two-fluid system.

\subsection{Discrete energy inequality}

Whenever a face $\sigma\in\mcE(K)$ is considered, $\sigma=\overrightarrow{K|L}$ we  use the
local orientation of the outer normal vectore
$\bn_{\sigma,K}$ and
$\jump{v_h}_{\sigma,K}=v_L-v_K.$
The following identity is the discrete counterpart of the renormalized
continuity equation.
\begin{Lemma}[Renormalized continuity equation]
	\label{L3-RCE}
	Let $(R_h^k,Q_h^k,\bu_h^k)\in\mcQ_h^{d+2}$ be a numerical solution, $k = 1,\ldots,N_T$.  Let
	$B\in C^2((0,\infty)^2)$ and $\phi_h\in\mcQ_h$.  Then
	\begin{align}
		&\int_{\bbT^d} \DD_t B(R_h^k,Q_h^k)\phi_h\,\dx
		-\sum_{\sigma\in\mcE}\int_\sigma
		F_h^{\up}[B(R_h^k,Q_h^k),\bu_h^k]_\sigma
		\jump{\phi_h}_\sigma\,\dd S_x
		\nonumber\\
		&\quad+
		\int_{\bbT^d} \phi_h
		\left(
		R_h^k\partial_RB(R_h^k,Q_h^k)
		+Q_h^k\partial_QB(R_h^k,Q_h^k)
		-B(R_h^k,Q_h^k)
		\right)
		\divh\bu_h^k\,\dx
		\nonumber\\
		&=-\frac1{\Delta t}\int_{\bbT^d}\phi_h
		\bigg[
		B(R_h^{k-1},Q_h^{k-1})-B(R_h^k,Q_h^k)\notag\\
		&\qquad -\partial_RB(R_h^k,Q_h^k)(R_h^{k-1}-R_h^k)
		-\partial_QB(R_h^k,Q_h^k)(Q_h^{k-1}-Q_h^k)
		\bigg] \,\dx
		\nonumber\\
		&\quad-
		\sum_{K\in\mcT}\int_K\phi_h
		\sum_{\sigma\in\mcE(K)}\frac{|\sigma|}{|K|}
		\bigg[
		\jump{B(R_h^k,Q_h^k)}_{\sigma,K}\notag\\
		&\qquad -\partial_RB(R_K^k,Q_K^k)\jump{R_h^k}_{\sigma,K}
		-\partial_QB(R_K^k,Q_K^k)\jump{Q_h^k}_{\sigma,K}
		\bigg]
		\nonumber\\
		&\qquad \times
		\left[
		h^\theta-
		\left(\avs{\bu_h^k}_\sigma\cdot\bn_{\sigma,K}\right)^-
		\right] \,\dx.
		\label{E3-RCE}
	\end{align}
\end{Lemma}
\begin{proof}
	Let $\phi_h\in\mcQ_h$ be arbitrary. Since
	\[
	\frac{\partial B}{\partial R}(R_h^k,Q_h^k)\phi_h,
	\qquad
	\frac{\partial B}{\partial Q}(R_h^k,Q_h^k)\phi_h
	\]
	belong to $\mcQ_h$, they are admissible test functions in the two discrete
	continuity equations. Testing the equations for $R_h^k$ and $Q_h^k$ by
	these functions, respectively, gives
	\begin{align*}
		&\int_{\bbT^d}
		\DD_tR_h^k
		\frac{\partial B}{\partial R}(R_h^k,Q_h^k)
		\phi_h\,\dx
		+
		\int_{\bbT^d}
		\divh^{\up}\bracR{R_h^k,\bu_h^k}
		\frac{\partial B}{\partial R}(R_h^k,Q_h^k)
		\phi_h\,\dx
		=0,
		\\
		&\int_{\bbT^d}
		\DD_tQ_h^k
		\frac{\partial B}{\partial Q}(R_h^k,Q_h^k)
		\phi_h\,\dx
		+
		\int_{\bbT^d}
		\divh^{\up}\bracR{Q_h^k,\bu_h^k}
		\frac{\partial B}{\partial Q}(R_h^k,Q_h^k)
		\phi_h\,\dx
		=0.
	\end{align*}

	For the time derivative terms, a direct calculation based
	on the definition of $\DD_t$ yields
	\begin{align}
		&\int_{\bbT^d}
		\DD_tR_h^k
		\frac{\partial B}{\partial R}(R_h^k,Q_h^k)
		\phi_h\,\dx
		+
		\int_{\bbT^d}
		\DD_tQ_h^k
		\frac{\partial B}{\partial Q}(R_h^k,Q_h^k)
		\phi_h\,\dx
		\notag\\
		&=
		\int_{\bbT^d}
		\DD_tB(R_h^k,Q_h^k)\phi_h\,\dx \label{timeder}\\
		& +
		\frac{1}{\Delta t}
		\int_{\bbT^d}\phi_h
		\bigg[
		B(R_h^{k-1},Q_h^{k-1})
		-
		B(R_h^k,Q_h^k)\notag\\
		&\qquad -
		\frac{\partial B}{\partial R}(R_h^k,Q_h^k)
		\bracR{R_h^{k-1}-R_h^k}
		-
		\frac{\partial B}{\partial Q}(R_h^k,Q_h^k)
		\bracR{Q_h^{k-1}-Q_h^k}
		\bigg]\dx.\notag
	\end{align}

	We next rewrite the convective terms. In the cellwise expressions below,
	$\bn=\bn_{\sigma,K}$ denotes the unit outer normal to $\sigma \in \partial K$.   By the definition of the numerical flux,
	\begin{align*}
		&\int_{\bbT^d}
		\divh^{\up}\bracR{R_h^k,\bu_h^k}
		\frac{\partial B}{\partial R}(R_h^k,Q_h^k)
		\phi_h\,\dx
		+
		\int_{\bbT^d}
		\divh^{\up}\bracR{Q_h^k,\bu_h^k}
		\frac{\partial B}{\partial Q}(R_h^k,Q_h^k)
		\phi_h\,\dx
		\\
		&=
		\sum_{K\in\mcT}
		\int_K
		\phi_h
		\frac{\partial B}{\partial R}(R_h^k,Q_h^k)
		\sum_{\sigma\in\mcE(K)\cap\mcE_{\rm int}}
		\frac{|\sigma|}{|K|}
		\bigg[
		R_h^{k,\up}\avs{\bu_h^k}_\sigma\cdot\bn
		-
		h^\theta\jump{R_h^k}
		\bigg]\dx
		\\
		&\quad+
		\sum_{K\in\mcT}
		\int_K
		\phi_h
		\frac{\partial B}{\partial Q}(R_h^k,Q_h^k)
		\sum_{\sigma\in\mcE(K)\cap\mcE_{\rm int}}
		\frac{|\sigma|}{|K|}
		\bigg[
		Q_h^{k,\up}\avs{\bu_h^k}_\sigma\cdot\bn
		-
		h^\theta\jump{Q_h^k}
		\bigg]\dx.
	\end{align*}
	Using
	\[
	R_h^{k,\up}-R_h^k
	=
	\begin{cases}
		0,
		&\avs{\bu_h^k}_\sigma\cdot\bn\geq0,\\
		\jump{R_h^k},
		&\avs{\bu_h^k}_\sigma\cdot\bn<0,
	\end{cases}
	\]
	and the analogous identity for $Q_h^k$, we obtain
	\begin{align*}
		&\int_{\bbT^d}
		\divh^{\up}\bracR{R_h^k,\bu_h^k}
		\frac{\partial B}{\partial R}(R_h^k,Q_h^k)
		\phi_h\,\dx
		+
		\int_{\bbT^d}
		\divh^{\up}\bracR{Q_h^k,\bu_h^k}
		\frac{\partial B}{\partial Q}(R_h^k,Q_h^k)
		\phi_h\,\dx
		\\
		&=
		\int_{\bbT^d}
		\phi_h
		\bigg[
		R_h^k\frac{\partial B}{\partial R}(R_h^k,Q_h^k)
		+
		Q_h^k\frac{\partial B}{\partial Q}(R_h^k,Q_h^k)
		\bigg]
		\divh\bu_h^k\,\dx
		\\
		&\quad+
		\sum_{K\in\mcT}
		\int_K
		\phi_h
		\frac{\partial B}{\partial R}(R_h^k,Q_h^k)
		\sum_{\sigma\in\mcE(K)\cap\mcE_{\rm int}}
		\frac{|\sigma|}{|K|}
		\jump{R_h^k}
		\bigg[
		\bracS{\avs{\bu_h^k}_\sigma\cdot\bn}^{-}
		-
		h^\theta
		\bigg]\dx
		\\
		&\quad+
		\sum_{K\in\mcT}
		\int_K
		\phi_h
		\frac{\partial B}{\partial Q}(R_h^k,Q_h^k)
		\sum_{\sigma\in\mcE(K)\cap\mcE_{\rm int}}
		\frac{|\sigma|}{|K|}
		\jump{Q_h^k}
		\bigg[
		\bracS{\avs{\bu_h^k}_\sigma\cdot\bn}^{-}
		-
		h^\theta
		\bigg]\dx.
	\end{align*}

	Define the numerical flux of the renormalized quantity by
	\[
	F_h^{\up}
	\bracS{B(R_h^k,Q_h^k),\bu_h^k}_\sigma
	=
	\Up
	\bracS{B(R_h^k,Q_h^k),\bu_h^k}_\sigma
	-
	h^\theta\jump{B(R_h^k,Q_h^k)}_\sigma.
	\]
	Adding and subtracting the corresponding numerical flux of
	$B(R_h^k,Q_h^k)$, and using the conservativity of the flux across each
	internal face, we derive
	\begin{align*}
		&\int_{\bbT^d}
		\divh^{\up}\bracR{R_h^k,\bu_h^k}
		\frac{\partial B}{\partial R}(R_h^k,Q_h^k)
		\phi_h\,\dx
		+
		\int_{\bbT^d}
		\divh^{\up}\bracR{Q_h^k,\bu_h^k}
		\frac{\partial B}{\partial Q}(R_h^k,Q_h^k)
		\phi_h\,\dx
		\\
		&=
		\int_{\bbT^d}
		\phi_h
		\bigg[
		R_h^k\frac{\partial B}{\partial R}(R_h^k,Q_h^k)
		+
		Q_h^k\frac{\partial B}{\partial Q}(R_h^k,Q_h^k)
		-
		B(R_h^k,Q_h^k)
		\bigg]
		\divh\bu_h^k\,\dx\\
		&\quad -\int_{\mcE_{\rm int}}
		F_h^{\up}
		\bracS{B(R_h^k,Q_h^k),\bu_h^k}_\sigma
		\jump{\phi_h}\,\dd S_x
		\\
		&+
		\sum_{K\in\mcT}
		\int_K
		\phi_h
		\sum_{\sigma\in\mcE(K)\cap\mcE_{\rm int}}
		\frac{|\sigma|}{|K|}
		\bigg[
		\jump{B(R_h^k,Q_h^k)}
		-
		\frac{\partial B}{\partial R}(R_h^k,Q_h^k)
		\jump{R_h^k}
		-
		\frac{\partial B}{\partial Q}(R_h^k,Q_h^k)
		\jump{Q_h^k}
		\bigg]\\
		&\qquad {}\times \bigg[
		h^\theta
		-
		\bracS{\avs{\bu_h^k}_\sigma\cdot\bn}^{-}
		\bigg]\dx.
	\end{align*}

	Combining this identity with the preceding formula for the time
	derivatives \eqref{timeder}  gives  the renormalized continuity equation
	\eqref{E3-RCE}.
\end{proof}

For brevity, we set
\[
\mathbf U_h^k=
\begin{pmatrix}R_h^k\\Q_h^k\end{pmatrix},
\qquad
\vrho_h^k=R_h^k+Q_h^k.
\]
Applying Lemma~\ref{L3-RCE} with $B=H$ and using
\eqref{E1-EIH} gives the discrete internal-energy
balance.
\begin{Lemma}[Discrete internal energy balance]
	\label{L3-DIE}
	Let $(R_h^k,Q_h^k,\bu_h^k)\in\mcQ_h^{d+2}$ be a numerical , $k=1, \dots, N_T$.  There
	exist measurable intermediate states
	\[
	\boldsymbol\xi_h^k(x)
	\in\co{\mathbf U_h^{k-1}(x)}{\mathbf U_h^k(x)},
	\qquad
	\boldsymbol\zeta_{h,\sigma}^k
	\in\co{\mathbf U_K^k}{\mathbf U_L^k},
	\quad \sigma=K|L,
	\]
	such that
	\begin{align}
		&\int_{\bbT^d}\DD_tH(R_h^k,Q_h^k)\,\dx
		-\sum_{\sigma\in\mcE}\int_\sigma
		\avs{\bu_h^k}_\sigma\cdot\bn_\sigma
		\jump{p_h^k}_\sigma\,\dd S_x\notag\\
		&\quad +
		\frac{\Delta t}{2}\int_{\bbT^d}
		(\DD_t\mathbf U_h^k)^{\rm T}
		D^2H(\boldsymbol\xi_h^k)
		\DD_t\mathbf U_h^k\,\dx
		\nonumber\\
		&\quad+
		\sum_{\sigma\in\mcE}\int_\sigma
		\jump{\mathbf U_h^k}_\sigma^{\rm T}
		D^2H(\boldsymbol\zeta_{h,\sigma}^k)
		\jump{\mathbf U_h^k}_\sigma
		\left(
		h^\theta+\frac12
		\left|\avs{\bu_h^k}_\sigma\cdot\bn_\sigma\right|
		\right)\,\dd S_x
		=0.
		\label{E3-DIE}
	\end{align}
\end{Lemma}

Combining \eqref{E3-DIE} with the momentum equation
tested by $\bu_h^k$ yields the full discrete energy balance.  For a scalar
quantity $r_h^k$, we denote by $r_h^{k,\up}$ its upwind trace on a face,
selected according to the sign of
$\avs{\bu_h^k}_\sigma\cdot\bn_\sigma$.
\begin{Theorem}[Discrete energy balance]

	Let $(R_h^k,Q_h^k,\bu_h^k)\in\mcQ_h^{d+2},$  $k=1,\ldots,N_T$, be numerical solutions obtained by the viscous upwind finite volume method \eqref{E2-FDS}. Then the following discrete energy balance holds
	\begin{align}
		&\DD_t\int_{\bbT^d}
		\left[
		\frac12\vrho_h^k|\bu_h^k|^2+H(R_h^k,Q_h^k)
		\right] \,\dx\notag\\
		&\quad +\mu\bracdB{\nabla_{\mcE}\bu_h^k}_{L^2(\bbT^d)}^2
		+(\lambda+\mu)\bracdB{\divh\bu_h^k}_{L^2(\bbT^d)}^2
		\nonumber\\
		&+
		\frac{\Delta t}{2}\int_{\bbT^d}
		\vrho_h^{k-1}|\DD_t\bu_h^k|^2\,\dx
		+
		\frac12\sum_{\sigma\in\mcE}\int_\sigma
		\vrho_h^{k,\up}
		\left|\avs{\bu_h^k}_\sigma\cdot\bn_\sigma\right|
		\bracB{\jump{\bu_h^k}_\sigma}^2\,\dd S_x\notag\\
		&\quad +
		h^\theta\sum_{\sigma\in\mcE}\int_\sigma
		\avs{\vrho_h^k}_\sigma
		\bracB{\jump{\bu_h^k}_\sigma}^2\,\dd S_x
		\nonumber\\
		&+
		\frac{\Delta t}{2}\int_{\bbT^d}
		(\DD_t\mathbf U_h^k)^{\rm T}
		D^2H(\boldsymbol\xi_h^k)
		\DD_t\mathbf U_h^k\,\dx\notag\\
		&\quad +
		\sum_{\sigma\in\mcE}\int_\sigma
		\jump{\mathbf U_h^k}_\sigma^{\rm T}
		D^2H(\boldsymbol\zeta_{h,\sigma}^k)
		\jump{\mathbf U_h^k}_\sigma
		\left(
		h^\theta+\frac12
		\left|\avs{\bu_h^k}_\sigma\cdot\bn_\sigma\right|
		\right)\,\dd S_x
		=0.
		\label{E3-DEB}
	\end{align}
\end{Theorem}

Summing \eqref{E3-DEB} over the time levels and using
\eqref{E2-divergence-bound}--\eqref{E2-discrete-sobolev} gives the
a priori estimates.
\begin{Corollary}[Uniform bounds]

	Let $(R_h,Q_h,\bu_h)$ be a numerical solution  obtained by the viscous upwind finite volume method \eqref{E2-FDS}. Let
	Assumption~\ref{A2-UPS} hold.  Then
	\begin{align}
		&\|\vrho_h|\bu_h|^2\|_{L^\infty(0,T;L^1(\bbT^d))}
		+\|R_h\|_{L^\infty(0,T;L^{\gamma^+}(\bbT^d))}
		+\|Q_h\|_{L^\infty(0,T;L^{\gamma^-}(\bbT^d))}
		\le C,\notag\\
		&\|R_h\bu_h\|_{L^\infty(0,T;L^{\frac{2\gamma^+}{\gamma^++1}}(\bbT^d))}
		+\|Q_h\bu_h\|_{L^\infty(0,T;L^{\frac{2\gamma^-}{\gamma^-+1}}(\bbT^d))}
		\le C,\notag\\
		&\|\nabla_{\mcE}\bu_h\|_{L^2(0,T;L^2(\bbT^d))}
		+\|\divh\bu_h\|_{L^2(0,T;L^2(\bbT^d))}
		+\|\bu_h\|_{L^2(0,T;L^6(\bbT^d))}
		\le C,\notag\\
		&h^\theta\int_0^T\sum_{\sigma\in\mcE}\int_\sigma
		\bracB{\jump{\bu_h}_\sigma}^2\,\dd S_x\dt
		\le C,\notag\\
		&\int_0^T\sum_{\sigma\in\mcE}\int_\sigma
		\jump{\mathbf U_h}_\sigma^{\rm T}
		D^2H(\boldsymbol\zeta_{h,\sigma})
		\jump{\mathbf U_h}_\sigma
		\left(
		h^\theta+\frac12
		\left|\avs{\bu_h}_\sigma\cdot\bn_\sigma\right|
		\right)\,\dd S_x\dt
		\le C,
		\label{E3-IESD}
	\end{align}
	where
	$\boldsymbol\zeta_{h,\sigma}(t)\in
	\co{\mathbf U_K(t)}{\mathbf U_L(t)}$ on each face
	$\sigma=K|L$.
\end{Corollary}

\subsection{Consistency}
In order to derive rigorous error estimate, we need to first prove the consistency of viscous finite volume method \eqref{E2-FDS}.

\begin{Lemma}[Bounds for the consistency analysis]
	\label{L3-consistency-bounds}
	Let Assumption~\ref{A2-UPS} hold. Denoting $\mathbf U_h=(R_h,Q_h)^{\rm T}$, it holds
	\begin{equation}
		\sum_{k=1}^{N_T}\|\mathbf U_h^k-\mathbf U_h^{k-1}\|_{L^2}^2
		+\int_0^T\sum_{\sigma\in\mcE}\int_\sigma
		\bigl(h^\theta+|\avs{\bu_h}_\sigma\cdot\bn_\sigma|\bigr)
		|\jump{\mathbf U_h}_\sigma|^2\,\dd S_x\dt\leq C \quad \mbox{ for } h \searrow 0.
		\label{E3-UJ}
	\end{equation}
	Moreover, for every $1\leq q\leq3$ and $h\searrow 0$
	\begin{equation}
		\int_0^T\sum_{\sigma\in\mcE}\int_\sigma
		|\avs{\bu_h}_\sigma|^q\,\dd S_x\dt
		\leq Ch^{-1}\|\bu_h\|_{L^q((0,T)\times\bbT^d)}^q
		\leq Ch^{-1}.
		\label{E3-TRACEU}
	\end{equation}
\end{Lemma}
\begin{proof}
	Applying Lemma~\ref{L3-RCE} with $B(R,Q)=R^2+Q^2$ and $\phi_h=1$,
	multiplying by $\Delta t$, summing over the time levels, and pairing
	the two cell contributions on each face, we obtain
	\begin{align*}
		&\|\mathbf U_h^{N_T}\|_{L^2}^2
		+\sum_{k=1}^{N_T}\|\mathbf U_h^k-\mathbf U_h^{k-1}\|_{L^2}^2
		+\int_0^T\sum_{\sigma\in\mcE}\int_\sigma
		\bigl(2h^\theta+|\avs{\bu_h}_\sigma\cdot\bn_\sigma|\bigr)
		|\jump{\mathbf U_h}_\sigma|^2\,\dd S_x\dt\\
		&=\|\mathbf U_h^0\|_{L^2}^2
		-\int_0^T\int_{\bbT^d}(R_h^2+Q_h^2)\divh\bu_h\,\dx\dt.
	\end{align*}
	The first term on the left-hand side is nonnegative.
	On the right-hand side, the uniform state bounds give
	$\|\mathbf U_h^0\|_{L^2}^2\leq C$.
	The remaining integral is estimated by
	\[
	\left|\int_0^T\int_{\bbT^d}(R_h^2+Q_h^2)\divh\bu_h\,\dx\dt\right|
	\leq\|R_h^2+Q_h^2\|_{L^2((0,T)\times\bbT^d)}
	\|\divh\bu_h\|_{L^2((0,T)\times\bbT^d)}\leq C.
	\]
	These bounds prove \eqref{E3-UJ}.

	Since $\vrho_h\geq\underline c$, the energy bound and
	\eqref{E2-discrete-sobolev} give uniform bounds for
	$\bu_h$ in $L^\infty(0,T;L^2)$ and $L^2(0,T;L^6)$.
	Spatial interpolation yields
	\begin{align*}
		\|\bu_h\|_{L^3((0,T)\times\bbT^d)}^3
		\leq\int_0^T\|\bu_h(t)\|_{L^2}^{3/2}
		\|\bu_h(t)\|_{L^6}^{3/2}\,\dt
		\leq C\|\bu_h\|_{L^\infty(0,T;L^2)}^{3/2}
		\|\bu_h\|_{L^2(0,T;L^6)}^{3/2}\leq C.
	\end{align*}
	Integrating \eqref{E2-face-average-bound} in time then proves
	\eqref{E3-TRACEU}.
\end{proof}

\begin{Theorem}[Consistency]
	\label{L3-endpoint}
	Let Assumption~\ref{A2-UPS} hold. Then viscous upwind finite volume method \eqref{E2-FDS} is consistent. Specifically,
	for every $\tau=t^k$, $k = 1, \dots,  N_T$, and  test functions
	$\vphi\in C^3([0,T]\times\bbT^d)$ and
	$\bfvphi\in C^3([0,T]\times\bbT^d;\bbR^d)$, it holds
	\begin{align}
		&\int_{\bbT^d}R_h^k\vphi(\tau)\,\dx
		-\int_{\bbT^d}R_h^0\vphi(0)\,\dx
		=\int_0^\tau\int_{\bbT^d}
		\bigl(R_h\partial_t\vphi+R_h\bu_h\cdot\nabla\vphi\bigr)
		\,\dx\dt+e_{h,k}^{R}(\vphi),
		\label{E3-ECR}\\
		&\int_{\bbT^d}Q_h^k\vphi(\tau)\,\dx
		-\int_{\bbT^d}Q_h^0\vphi(0)\,\dx
		=\int_0^\tau\int_{\bbT^d}
		\bigl(Q_h\partial_t\vphi+Q_h\bu_h\cdot\nabla\vphi\bigr)
		\,\dx\dt+e_{h,k}^{Q}(\vphi),
		\label{E3-ECQ}\\
		&\int_{\bbT^d}\vrho_h^k\bu_h^k\cdot\bfvphi(\tau)\,\dx
		-\int_{\bbT^d}\vrho_h^0\bu_h^0\cdot\bfvphi(0)\,\dx\notag\\
		&\quad =\int_0^\tau\int_{\bbT^d}
		\bigl[\vrho_h\bu_h\cdot\partial_t\bfvphi
		+(\vrho_h\bu_h\otimes\bu_h):\nabla\bfvphi
		+p_h\div\bfvphi\bigr]\,\dx\dt\notag\\
		&-\mu\int_0^\tau\int_{\bbT^d}
		\nabla_{\mcE}\bu_h:\nabla\bfvphi\,\dx\dt -(\lambda+\mu)\int_0^\tau\int_{\bbT^d}
		\divh\bu_h\,\div\bfvphi\,\dx\dt
		+\mathbf e_{h,k}^{m}(\bfvphi).
		\label{E3-ECM}
	\end{align}
	The consistency errors $e_{h,k}^{R}$, $e_{h,k}^{Q}$, and
	$\mathbf e_{h,k}^{m}$ are accumulated over $[0,t^k)$ and satisfy,
	uniformly in $h \approx \Delta t\searrow 0$, and $k$
	\begin{equation}
		\begin{aligned}
			|e_{h,k}^{R}(\vphi)|+
			|e_{h,k}^{Q}(\vphi)|
			&\leq C\bigl(h^{1/2}+(\Delta t)^{1/2}\bigr)\|\vphi\|_{C^3},\\
			|\mathbf e_{h,k}^{m}(\bfvphi)|
			&\leq C\bigl(h^{1/2}+(\Delta t)^{1/2}\bigr)\|\bfvphi\|_{C^3}.
		\end{aligned}
		\label{E3-ECRB}
	\end{equation}
\end{Theorem}

\begin{proof}
	We fix $\tau=t^k$ and set
	\[
	\vphi_h^n=\Pim\vphi(t^n),\qquad
	\bfvphi_h^n=\Pim\bfvphi(t^kn).
	\]
	We test the two mass equations in \eqref{E2-FDS} with $\vphi_h^n$
	and the momentum equation with $\bfvphi_h^n$. We then multiply the resulting
	identities by $\Delta t$ and sum over $n=1,\ldots,k$. Let $\vphi_h,\bfvphi_h$ denote
	the piecewise constant time reconstructions of these test functions, cf.~\eqref{E2-PCTE}.
	For the time discretization and convective fluxes, we use the common notation
	\[
	r_h\in\{R_h,Q_h,\vrho_hu_{1,h},\ldots,\vrho_hu_{d,h}\},
	\]
	where, for $r_h=\vrho_hu_{i,h}$, $\vphi$ denotes the corresponding
	component of $\bfvphi$.

	\smallskip
	\noindent\textbf{Time discretization.}
	We adapt the argument in \cite[Section~8.1]{feireisl2021numerical}
	to the finite time interval, retaining the terminal contribution at $\tau$. This gives
	\[
	\left|\Delta t\sum_{n=1}^k\int_{\bbT^d}
	\DD_t r_h^n\vphi_h^n\,\dx
	-\left[\int_{\bbT^d}r_h\vphi\,\dx\right]_0^\tau
	+\int_0^\tau\int_{\bbT^d}r_h\partial_t\vphi\,\dx\dt\right|
	\leq C\Delta t\|\vphi\|_{C^2}.
	\]

	\smallskip
	\noindent\textbf{Convective fluxes.}
	Applying \cite[Section~10.3]{feireisl2021numerical}
	over $(0,\tau)$ yields
	\[
	\int_0^\tau\int_{\bbT^d}r_h\bu_h\cdot\nabla\vphi\,\dx\dt
	-\int_0^\tau\sum_{\sigma\in\mcE}\int_\sigma
	F_h^{\up}[r_h,\bu_h]_\sigma\jump{\vphi_h}_\sigma\,\dd S_x\dt
	=\sum_{j=1}^4 E_j(r_h,\vphi),
	\]
	where
	\begin{align*}
		E_1(r_h,\vphi)
		&=\frac12\int_0^\tau\sum_{\sigma\in\mcE}\int_\sigma
		|\avs{\bu_h}_\sigma\cdot\bn_\sigma|
		\jump{r_h}_\sigma\jump{\vphi_h}_\sigma\,\dd S_x\dt,\\
		E_2(r_h,\vphi)
		&=\frac14\int_0^\tau\sum_{\sigma\in\mcE}\int_\sigma
		(\jump{\bu_h}_\sigma\cdot\bn_\sigma)
		\jump{r_h}_\sigma\jump{\vphi_h}_\sigma\,\dd S_x\dt,\\
		E_3(r_h,\vphi)
		&=\int_0^\tau\int_{\bbT^d}
		r_h\bu_h\cdot(\nabla\vphi-\nablah\vphi_h)\,\dx\dt,\\
		E_4(r_h,\vphi)
		&=h^\theta\int_0^\tau\sum_{\sigma\in\mcE}\int_\sigma
		\jump{r_h}_\sigma\jump{\vphi_h}_\sigma\,\dd S_x\dt.
	\end{align*}

	We proceed by estimating these error terms.
	For $E_1$ in the two mass equations, we use
	$|\jump{R_h}_\sigma|+|\jump{Q_h}_\sigma|\leq C\,|\jump{\mathbf U_h}_\sigma|$.
	By the Cauchy--Schwarz inequality, \eqref{E3-UJ}, and \eqref{E3-TRACEU} with $q=1$, we have
	\begin{align*}
		|E_1(R_h,\vphi)|+|E_1(Q_h,\vphi)|
		&\leq Ch\|\vphi\|_{C^1}
		\left(\int_0^\tau\sum_{\sigma\in\mcE}\int_\sigma
		|\avs{\bu_h}_\sigma\cdot\bn_\sigma|\,|\jump{\mathbf U_h}_\sigma|^2
		\,\dd S_x\dt\right)^{1/2}\\
		&\quad\times
		\left(\int_0^\tau\sum_{\sigma\in\mcE}\int_\sigma
		|\avs{\bu_h}_\sigma|\,\dd S_x\dt\right)^{1/2}
		\leq Ch^{1/2}\|\vphi\|_{C^1}.
	\end{align*}

	For the momentum equation, let $\vphi_i$ and $\vphi_{i,h}$ denote the $i$th
	components of $\bfvphi$ and $\bfvphi_h$, respectively.
	We then use the uniform bound on the density, the Cauchy--Schwarz inequality, \eqref{E3-UJ}, and \eqref{E3-TRACEU} with $q=1,3$
	to obtain
	\begin{align*}
		&\sum_{i=1}^d |E_1(\vrho_h u_{i,h},\vphi_i)|\\
		&=\frac12\sum_{i=1}^d\left|\int_0^\tau\sum_{\sigma\in\mcE}\int_\sigma
		|\avs{\bu_h}_\sigma\cdot\bn_\sigma|\,
		\bigl(\avs{\vrho_h}_\sigma\jump{u_{i,h}}_\sigma
		+\avs{u_{i,h}}_\sigma\jump{\vrho_h}_\sigma\bigr)
		\jump{\vphi_{i,h}}_\sigma\,\dd S_x\dt\right|\\
		&\leq Ch\|\bfvphi\|_{C^1}\int_0^\tau\sum_{\sigma\in\mcE}\int_\sigma
		|\avs{\bu_h}_\sigma\cdot\bn_\sigma|\,
		\bigl(|\jump{\bu_h}_\sigma|+
		|\avs{\bu_h}_\sigma|\,|\jump{\vrho_h}_\sigma|\bigr)\,\dd S_x\dt\\
		&\leq Ch\|\bfvphi\|_{C^1}\biggl[
		\biggl(\int_0^\tau\sum_{\sigma\in\mcE}\int_\sigma
		|\avs{\bu_h}_\sigma\cdot\bn_\sigma|\,|\jump{\bu_h}_\sigma|^2\,\dd S_x\dt\biggr)^{1/2}\\
		&\qquad {}\times \biggl(\int_0^\tau\sum_{\sigma\in\mcE}\int_\sigma
		|\avs{\bu_h}_\sigma|\,\dd S_x\dt\biggr)^{1/2}\\
		&\hphantom{mm}+
		\biggl(\int_0^\tau\sum_{\sigma\in\mcE}\int_\sigma
		|\avs{\bu_h}_\sigma\cdot\bn_\sigma|\,|\jump{\vrho_h}_\sigma|^2\,\dd S_x\dt\biggr)^{1/2}\\
		&\qquad {}\times \biggl(\int_0^\tau\sum_{\sigma\in\mcE}\int_\sigma
		|\avs{\bu_h}_\sigma|^3\,\dd S_x\dt\biggr)^{1/2}\biggr]\\
		&\leq Ch^{1/2}\|\bfvphi\|_{C^1}.
	\end{align*}

	For $E_2$ in the two mass equations, Assumption~\ref{A2-UPS} gives
	$|\jump{R_h}_\sigma|+|\jump{Q_h}_\sigma|\leq C$ on every face.
	Using \eqref{E2-projection-jump} and the Cauchy--Schwarz inequality, we obtain
	\begin{align*}
		&|E_2(R_h,\vphi)|+|E_2(Q_h,\vphi)|
		\leq \frac14\int_0^\tau\sum_{\sigma\in\mcE}\int_\sigma
		|\jump{\bu_h}_\sigma\cdot\bn_\sigma|\,
		\bigl(|\jump{R_h}_\sigma|+|\jump{Q_h}_\sigma|\bigr)
		|\jump{\vphi_h}_\sigma|\,\dd S_x\dt\\*
		&\leq Ch\|\vphi\|_{C^1}
		\biggl(\int_0^\tau\sum_{\sigma\in\mcE}\int_\sigma
		\frac{|\jump{\bu_h}_\sigma|^2}{d_\sigma}\,\dd S_x\dt\biggr)^{1/2}
		\biggl(\int_0^\tau\sum_{\sigma\in\mcE}\int_\sigma
		d_\sigma\,\dd S_x\dt\biggr)^{1/2}
		\leq Ch\|\vphi\|_{C^1}.
	\end{align*}

	For the momentum equation, \eqref{E2-projection-jump}, the Cauchy--Schwarz inequality, and \eqref{E2-DGJI} yield
	\begin{align*}
		\sum_{i=1}^d |E_2(\vrho_h u_{i,h},\vphi_i)|
		&\leq \frac14\int_0^\tau\sum_{\sigma\in\mcE}\int_\sigma
		|\jump{\bu_h}_\sigma\cdot\bn_\sigma|
		\sum_{i=1}^d|\jump{\vrho_h u_{i,h}}_\sigma|\,|\jump{\vphi_{i,h}}_\sigma|
		\,\dd S_x\dt\\*
		&\leq Ch\|\bfvphi\|_{C^1}\|\nabla_{\mcE}\bu_h\|_{L^2((0,\tau)\times\bbT^d)}
		\biggl(\int_0^\tau\sum_{\sigma\in\mcE}\int_\sigma
		d_\sigma|\jump{\vrho_h\bu_h}_\sigma|^2\,\dd S_x\dt\biggr)^{1/2}\\*
		&\leq Ch\|\bfvphi\|_{C^1}\|\nabla_{\mcE}\bu_h\|_{L^2((0,\tau)\times\bbT^d)}
		\|\vrho_h\bu_h\|_{L^2((0,\tau)\times\bbT^d)}
		\leq Ch\|\bfvphi\|_{C^1}.
	\end{align*}
	Here, we use
	$|\jump{\vrho_h\bu_h}_\sigma|^2\leq 2(|\vrho_K\bu_K|^2+|\vrho_L\bu_L|^2)$.
	For the last step, $\vrho_h\leq\overline c$ and
	the energy bound \eqref{E3-IESD} give
	\[
	\|\vrho_h\bu_h\|_{L^2((0,\tau)\times\bbT^d)}^2
	\leq \overline c\int_0^\tau\int_{\bbT^d}\vrho_h|\bu_h|^2\,\dx\dt
	\leq \overline c\,\tau\|\vrho_h|\bu_h|^2\|_{L^\infty(0,\tau;L^1(\bbT^d))}
	\leq C\tau .
	\]

	For $E_3$, the smoothness of the test function gives
	\begin{align*}
		\|\nablah\vphi_h(t)-\nabla\vphi(t)\|_{L^\infty(\bbT^d)}
		\leq C(h+\Delta t)\|\vphi\|_{C^2}
	\end{align*}
	for $t\in(t^{n-1},t^n]$.
	Combining this with $\|r_h\bu_h\|_{L^1}\leq\|r_h\|_{L^2}\|\bu_h\|_{L^2}\leq C$
	yields $|E_3(r_h,\vphi)|\leq C(h+\Delta t)\|\vphi\|_{C^2}$.

	For $E_4$, the estimates for $E_1$ give
	$|\jump{r_h}_\sigma|\leq C\bigl(|\jump{\bu_h}_\sigma|
	+(1+|\avs{\bu_h}_\sigma|)|\jump{\mathbf U_h}_\sigma|\bigr)$.
	Using \eqref{E2-projection-jump}, \eqref{E3-TRACEU} with $q=2$, and the Cauchy--Schwarz inequality, we obtain
	\begin{align*}
		|E_4(r_h,\vphi)|
		&\leq Ch^{1+\theta/2}\|\vphi\|_{C^1}
		\biggl(\int_0^\tau\sum_{\sigma\in\mcE}\int_\sigma
		h^\theta\bigl(|\jump{\mathbf U_h}_\sigma|^2+|\jump{\bu_h}_\sigma|^2\bigr)
		\,\dd S_x\dt\biggr)^{1/2}\\
		&\quad {}\times \biggl(\int_0^\tau\sum_{\sigma\in\mcE}\int_\sigma
		\bigl(1+|\avs{\bu_h}_\sigma|^2\bigr)\,\dd S_x\dt\biggr)^{1/2}\\*
		&\leq Ch^{1+\theta/2}h^{-1/2}\|\vphi\|_{C^1}
		=Ch^{(1+\theta)/2}\|\vphi\|_{C^1}.
	\end{align*}

	\smallskip
	\noindent\textbf{Pressure term.}
	Discrete summation by parts, as in
	\cite[Section~10.3]{feireisl2021numerical}, gives
	\[
	\sum_{\sigma\in\mcE}\int_\sigma
	\avs{p_h}_\sigma\,\bn_\sigma\cdot\jump{\bfvphi_h}_\sigma\,\dd S_x
	=\int_{\bbT^d}p_h\divh\bfvphi_h\,\dx .
	\]
	Applying \eqref{E2-divergence-consistency} to the smooth test function $\bfvphi$, we obtain
	\[
	\|\divh\bfvphi_h-\div\bfvphi\|_{L^\infty}
	\leq C(h+\Delta t)\|\bfvphi\|_{C^2}.
	\]
	Consequently,
	\[
	\left|\int_0^\tau\int_{\bbT^d}p_h(\divh\bfvphi_h-\div\bfvphi)\,\dx\dt\right|
	\leq \|p_h\|_{L^1}\|\divh\bfvphi_h-\div\bfvphi\|_{L^\infty}
	\leq C(h+\Delta t)\|\bfvphi\|_{C^2}.
	\]

	\smallskip
	\noindent\textbf{Viscous terms.}
	As in the pressure estimate, we combine the projection estimates
	\eqref{E2-gradient-consistency}--\eqref{E2-divergence-consistency}
	with the energy bound \eqref{E3-IESD} to obtain
	\begin{align*}
		&\left|\mu\int_0^\tau\int_{\bbT^d}
		\nabla_{\mcE}\bu_h:(\nabla_{\mcE}\bfvphi_h-\nabla\bfvphi)\,\dx\dt\right|\\
		&\leq\mu\|\nabla_{\mcE}\bu_h\|_{L^2}
		\|\nabla_{\mcE}\bfvphi_h-\nabla\bfvphi\|_{L^2}
		\leq C(h+\Delta t)\|\bfvphi\|_{C^2},\\
		&\left|(\lambda+\mu)\int_0^\tau\int_{\bbT^d}
		\divh\bu_h(\divh\bfvphi_h-\div\bfvphi)\,\dx\dt\right|\\
		&\leq|\lambda+\mu|\,\|\divh\bu_h\|_{L^2}
		\|\divh\bfvphi_h-\div\bfvphi\|_{L^2}
		\leq C(h+\Delta t)\|\bfvphi\|_{C^2}.
	\end{align*}
\end{proof}

\section{Error estimates}
\label{S4-error}

In this section, we present the main result on the rigorous error estimates between a numerical solution of the viscous upwind finite volume method and the strong solution of compressible two-fluid system \eqref{E1-RFS}.

\begin{Theorem}[Error estimates]
	\label{T4-error}
	Let Assumptions~\ref{A1-SRS} and~\ref{A2-UPS} hold. Let $(R_h,Q_h,\bu_h)$ be a numerical solution
	of the viscous upwind finite volume method \eqref{E2-FDS}  and let $(R,Q,\bu)$  be the strong solution of ompressible two-fluid system \eqref{E1-RFS}. The the following error estimates hold
	\begin{align}
		&\sup_{0\leq t\leq T}
		\bigl(\|R_h-R\|_{L^2}+\|Q_h-Q\|_{L^2}+\|\bu_h-\bu\|_{L^2}\bigr)
		\leq C (h^{1/4} + \Delta t^{1/4}),
		\label{E4-L2-rate}\\
		&\sup_{0\leq t\leq T}
		\biggl(\|\alpha_h-\alpha\|_{L^2}
		+\sum_{\pm}\|\vrho_{\pm,h}-\vrho_\pm\|_{L^2}
		+\|p_h-p\|_{L^2}\biggr)
		\leq  C (h^{1/4} + \Delta t^{1/4}),
		\label{E4-physical-rate}\\
		&\|\nabla_{\mcE}\bu_h-\nabla\bu\|_{L^2((0,T)\times\bbT^d)}
		+\|\divh\bu_h-\div\bu\|_{L^2((0,T)\times\bbT^d)}
		\leq  C (h^{1/4} + \Delta t^{1/4}).
		\label{E4-gradient-rate}
	\end{align}
	Here, the positive constant $C$ is independent of $h$ and $\Delta t$.
\end{Theorem}

The rest of this section is devoted to proving
Theorem~\ref{T4-error}.  Following
\cite{lebot2026low}, we first introduce a relative
entropy by combining the thermodynamic relative energy with a Kullback
relative entropy of the partial masses.
We then derive discrete inequalities for its two parts and conclude
the proof by using a discrete Gronwall argument.

\subsection{The relative entropy}

For a fixed shift $a>0$, and $h \searrow 0$ we define the relative entropy by
\begin{equation}
	\mathcal E_{a,h}(t):=\mathcal E_h^{\mathrm{T}}(t)
	+\mathcal E_{a,h}^{\mathrm{K}}(t),
	\label{E4-fullE}
\end{equation}
where the thermodynamic and Kullback parts are defined as follows.

The thermodynamic part is
\begin{equation}
	\mathcal E_h^{\mathrm{T}}(t)
	:=\int_{\bbT^d}\left[\frac12\vrho_h|\bu_h-\bu|^2
	+H(R_h,Q_h\mid R,Q)\right](t)\,\dx,
	\label{E4-Eth}
\end{equation}
where
\begin{equation*}
	\begin{aligned}
		H(R_h,Q_h\mid R,Q)
		&:=H(R_h,Q_h)-H(R,Q)\\
		&\quad -\partial_RH(R,Q)(R_h-R)-\partial_QH(R,Q)(Q_h-Q).
	\end{aligned}
	\label{E4-Hrel}
\end{equation*}
Note that in literature $\mathcal E^{\mathrm{T}}$ is also called relative energy as it is the Bregman distance of the convex energy.
If $H_\pm(z\mid r):=H_\pm(z)-H_\pm(r)-H_\pm'(r)(z-r)$,
the algebraic pressure closure gives the exact identity
\begin{equation}
	H(R_h,Q_h\mid R,Q)
	=\alpha_h H_+(\vrho_{+,h}\mid\vrho_+)
	+(1-\alpha_h)H_-(\vrho_{-,h}\mid\vrho_-).
	\label{E4-phase-H}
\end{equation}
Indeed, thanks to the algebraic closure $p_+(\varrho_+)=p_-(\varrho_-)$, one observes that
\begin{align*}
	& H(R_h,Q_h\mid R,Q)
	=H(R_h,Q_h)+ p(R,Q)- \partial_RH(R,Q) R_h - \partial_Q H(R,Q) Q_h \\
	&\quad
	= \alpha_h H_+ (\vrho_{+,h}) + (1-\alpha_h) H_- (\vrho_{-,h})
	+ p(R,Q)\\
	&\qquad - \frac{\gamma^+}{\gamma^+-1}Z^{\gamma^+-1} R_h
	-\frac{\gamma^-}{\gamma^--1}Z^{\gamma^+-\gamma} Q_h \\
	&\quad
	=  \alpha_h H_+ (\vrho_{+,h}) + (1-\alpha_h) H_- (\vrho_{-,h})
	+ p(R,Q)\\
	&\qquad -
	H_+'(\varrho_+ ) \alpha_h \vrho_{+,h}
	-H_-'(\varrho_- ) (1- \alpha_h) \vrho_{-,h} \\
	&\quad
	=
	\alpha_h H_+ (\vrho_{+,h}) + (1-\alpha_h) H_- (\vrho_{-,h})
	+ \alpha_h p_+(\varrho_+)+ (1-\alpha_h) p_-(\varrho_-)\\
	&\qquad -
	H_+'(\varrho_+ ) \alpha_h \vrho_{+,h}
	-H_-'(\varrho_- ) (1- \alpha_h) \vrho_{-,h} \\
	& \quad
	= \alpha_h  \Big(
	H_+ (\vrho_{+,h})+ p_+(\varrho_+)- H_+'(\varrho_+ ) \vrho_{+,h}
	\Big)\\
	&\qquad +
	(1-\alpha_h  ) \Big(
	H_- (\vrho_{-,h})+ p_-(\varrho_-)- H_-'(\varrho_- ) \vrho_{-,h}
	\Big) \\
	& \quad
	=\alpha_h H_+(\vrho_{+,h}\mid\vrho_+)
	+(1-\alpha_h)H_-(\vrho_{-,h}\mid\vrho_-),
\end{align*}
where we have used the fact that $R\partial_RH(R,Q)+Q\partial_QH(R,Q)-H(R,Q)=p(R,Q)$.

For $z\geq0$, we define the shifted logarithmic entropy as
\[
K_a(z):=(z+a)\log(z+a)-(z+a).
\]
The Kullback part is given by
\begin{equation}
	\mathcal E_{a,h}^{\mathrm{K}}(t):=\int_{\bbT^d}
	\bigl[K_a(R_h\mid R)+K_a(Q_h\mid Q)\bigr](t)\,\dx,
	\label{E4-KL}
\end{equation}
where
\begin{align*}
	K_a(R_h\mid R)&:=K_a(R_h)-K_a(R)-K_a'(R)(R_h-R),\\
	K_a(Q_h\mid Q)&:=K_a(Q_h)-K_a(Q)-K_a'(Q)(Q_h-Q).
\end{align*}
The positive shift makes \eqref{E4-KL} well-defined even when a partial
mass vanishes.

\begin{Lemma}
	\label{L4-coercivity}
	Under the preceding assumptions, there are constants $c,C>0$, depending
	on $a>0$ and the uniform bounds from  Assumptions~\ref{A1-SRS} and~\ref{A2-UPS},
	but independent of $h$,
	such that
	\begin{equation}
		\begin{aligned}
			&c\bigl(\|\bu_h-\bu\|_{L^2}^2+\|R_h-R\|_{L^2}^2+\|Q_h-Q\|_{L^2}^2\bigr)
			\leq\mathcal E_{a,h}\\
			&\qquad \leq C\bigl(\|\bu_h-\bu\|_{L^2}^2+\|R_h-R\|_{L^2}^2+\|Q_h-Q\|_{L^2}^2\bigr).
		\end{aligned}
		\label{E4-equivalence}
	\end{equation}
	Moreover,
	\begin{equation}
		\|\alpha_h-\alpha\|_{L^2}^2
		+\sum_{\pm}\|\vrho_{\pm,h}-\vrho_\pm\|_{L^2}^2
		+\|p_h-p\|_{L^2}^2
		\leq C\mathcal E_{a,h}.
		\label{E4-physical-control}
	\end{equation}
\end{Lemma}
\begin{proof}
	For $z,r\geq0$, differentiation with respect to the first argument gives
	\[
	\partial_z K_a(z\mid r)=\log\frac{z+a}{r+a},\qquad
	\partial_z^2 K_a(z\mid r)=\frac{1}{z+a},\qquad
	K_a(r\mid r)=\left.\partial_z K_a(z\mid r)\right|_{z=r}=0.
	\]
	By Assumptions~\ref{A1-SRS} and~\ref{A2-UPS}, we see that
	\[
	(R,Q),(R_h,Q_h)\in\mathcal C
	:=\{(r,q):r,q\geq0,\ c_\vrho\leq r+q\leq C_\vrho\},
	\]
	for constants $0<c_\vrho\leq C_\vrho$ independent of $h$.
	Since $1/(C_\vrho+a)\leq\partial_z^2K_a(z\mid r)\leq1/a$
	for $0\leq z\leq C_\vrho$, we obtain
	\begin{equation}
		\begin{aligned}
			\frac{|R_h-R|^2+|Q_h-Q|^2}{2(C_\vrho+a)}
			\leq K_a(R_h\mid R)+K_a(Q_h\mid Q)
			\leq\frac{|R_h-R|^2+|Q_h-Q|^2}{2a}.
		\end{aligned}
		\label{E4-KL-pointwise}
	\end{equation}

	Next, $Z$ and $Z^{-1}$ are bounded on $\mathcal C$.  Indeed, the closure
	gives $r+q=\alpha Z+(1-\alpha)Z^\gamma$ with $0\leq\alpha\leq1$,
	and hence
	\[
	\min\{c_\vrho,c_\vrho^{1/\gamma}\}
	\leq Z(r,q)\leq
	\max\{C_\vrho,C_\vrho^{1/\gamma}\},\qquad (r,q)\in\mathcal C.
	\]
	Together with $\gamma(1-\alpha)+\alpha\geq1$, the Hessian formula
	\eqref{E1-HME} shows that $D^2H$ is bounded and positive semidefinite
	on the convex set $\mathcal C$.  Hence,
	\[
	0\leq H(R_h,Q_h\mid R,Q)
	\leq C\bigl(|R_h-R|^2+|Q_h-Q|^2\bigr).
	\]
	The kinetic term satisfies the pointwise bounds
	\[
	\frac{c_\vrho}{2}|\bu_h-\bu|^2
	\leq\frac12\vrho_h|\bu_h-\bu|^2
	\leq\frac{C_\vrho}{2}|\bu_h-\bu|^2.
	\]
	Adding these inequalities to \eqref{E4-KL-pointwise} and integrating
	over $\bbT^d$ proves \eqref{E4-equivalence}.

	Finally, the differentiation formulas in Subsection~\ref{S1-BFM} and
	the bounds for $Z$ on $\mathcal C$ show that
	$\alpha$, $\vrho_+=Z$, $\vrho_-=Z^\gamma$ and $p$, viewed as functions
	of $(R,Q)$, have uniformly bounded first derivatives on $\mathcal C$.
	Together with \eqref{E4-equivalence}, this proves
	\eqref{E4-physical-control}.
\end{proof}

\begin{Remark}[The unshifted entropy]
	\label{R4-unshifted}
	If the strong initial data satisfy $R_0,Q_0\geq c_0>0$, the continuity
	equations and the smoothness of $\bu$ give
	$R,Q\geq c_0\exp(-\int_0^T\|\div\bu\|_{L^\infty}\,\dt)>0$.
	One may then take $a=0$ in the relative entropy and obtain the same
	error estimate below, with constants depending on this lower bound
	and with $x\log x \to 0$ as $x \to 0$.  This recovers the Kullback entropy, cf.~Lebot  \cite{lebot2026low}. Relative entropy \eqref{E4-Eth} is the corresponding thermodynamic part.
\end{Remark}

\subsection{Discrete relative entropy inequalities}
The aim of this section is to derive discrete relative entropy inequalities of thermodynamics and Kullback entropies.

For $\tau=t^k$, we set
\begin{equation}
	\mathcal D_h(\tau):=\int_0^\tau\int_{\bbT^d}
	\Big(
	\mu|\nabla_{\mcE}\bu_h-\nabla\bu|^2
	+(\lambda+\mu)|\divh\bu_h-\div\bu|^2
	\Big)
	\,\dx\dt.
	\label{E4-Dh}
\end{equation}
Here, $\lambda+\mu\geq0$ follows from our assumption that $2\mu+d\lambda\geq0$,
$d = 2,3$.  We apply piecewise constant reconstruction in time given in \eqref{E2-PCTE},
and entropies are evaluated using the strong solution at $t^k$.

\begin{Lemma}[Thermodynamic relative energy]
	\label{L4-thermal}
	For every $k=1,\ldots,N_T$, it holds
	\begin{equation}
		\mathcal E_h^{\mathrm{T}}(t^k)+\mathcal D_h(t^k)
		\leq\mathcal E_h^{\mathrm{T}}(0)
		+\int_0^{t^k}\overline{\mathcal R}_h(t)\,\dt
		+C\bigl(h^{1/2}+\Delta t^{1/2}\bigr),
		\label{E4-thermal-ineq}
	\end{equation}
	where
	\begin{align}
		\overline{\mathcal R}_h:={}&
		-\int_{\bbT^d}\vrho_h(\bu_h-\bu)\otimes(\bu_h-\bu):\nabla\bu\,\dx\notag\\
		&-\int_{\bbT^d}\bigl[p_h-p-\partial_Rp(R,Q)(R_h-R)
		-\partial_Qp(R,Q)(Q_h-Q)\bigr]
		\div\bu\,\dx\notag\\
		&-\int_{\bbT^d}\frac{\vrho_h-\vrho}{\vrho}(\bu_h-\bu)\cdot
		\bigl[\mu\Delta\bu+(\lambda+\mu)\nabla\div\bu\bigr]\,\dx\notag\\
		&+\int_{\bbT^d}
		\left(\frac{\vrho_h-\vrho}{\vrho}R-(R_h-R)\right)
		(\bu_h-\bu)\cdot\nabla \partial_RH(R,Q)\,\dx\notag\\
		&+\int_{\bbT^d}
		\left(\frac{\vrho_h-\vrho}{\vrho}Q-(Q_h-Q)\right)
		(\bu_h-\bu)\cdot\nabla \partial_QH(R,Q)\,\dx.
		\label{E4-thermal-rem}
	\end{align}
\end{Lemma}
\begin{proof}
	In this proof, we fix $\tau=t^k$ and write $H_R=\partial_RH(R,Q), H_Q=\partial_QH(R,Q)$, and use the same convention for the second
	derivatives of $H$ and the first derivatives of $p$.
	It follows from \eqref{E1-EIH} that
	\[
	H(R_h,Q_h\mid R,Q)
	=H(R_h,Q_h)-R_hH_R-Q_hH_Q+p.
	\]
	Expanding the kinetic part therefore gives
	\begin{equation}
		\begin{aligned}
			\mathcal E_h^{\mathrm{T}}(t)
			={}&\int_{\bbT^d}\left[\frac12\vrho_h|\bu_h|^2+H(R_h,Q_h)\right](t)\,\dx
			-\int_{\bbT^d}(\vrho_h\bu_h\cdot\bu)(t)\,\dx\\
			&\quad +\int_{\bbT^d}\left[\frac12\vrho_h|\bu|^2-R_hH_R-Q_hH_Q+p\right](t)\,\dx.
		\end{aligned}
		\label{E4-thermal-expanded}
	\end{equation}
	Then, we use $\bfvphi=\bu$ in the balance of
	momentum, $\vphi=|\bu|^2/2$ in the sum of the two continuity
	identities, and $\vphi=H_R$, $\vphi=H_Q$ in the $R_h$ and $Q_h$
	identities, respectively. Next, we subtract the momentum identity and the
	last two continuity identities from the energy inequality obtained
	by summing \eqref{E3-DEB}, and add the $|\bu|^2/2$ identity.
	It is easy to observe that
	\[
	\int_{\bbT^d}p(\tau)\,\dx-\int_{\bbT^d}p(0)\,\dx
	=\int_0^\tau\int_{\bbT^d}\partial_t p\,\dx\dt.
	\]
	With the help of \eqref{E4-thermal-expanded}, we obtain
	\begin{equation}
		\begin{aligned}
			&\mathcal E_h^{\mathrm{T}}(\tau)
			+\int_0^\tau\int_{\bbT^d}
			\Big(
			\mu|\nabla_{\mcE}\bu_h|^2+(\lambda+\mu)|\divh\bu_h|^2
			\Big)
			\,\dx\dt \leq\mathcal E_h^{\mathrm{T}}(0) \\
			&\quad
			+\int_0^\tau\int_{\bbT^d}\biggl[
			\vrho_h\partial_t\frac{|\bu|^2}{2}
			+\vrho_h\bu_h\cdot\nabla\frac{|\bu|^2}{2}
			-\vrho_h\bu_h\cdot\partial_t\bu\\
			&\qquad -\vrho_h(\bu_h\otimes\bu_h):\nabla\bu-p_h\div\bu
			-R_h(\partial_tH_R+\bu_h\cdot\nabla H_R)
			\\
			&\qquad
			-Q_h(\partial_tH_Q+\bu_h\cdot\nabla H_Q)+\partial_t p
			\biggr]\,\dx\dt\\
			&\quad +\int_0^\tau\int_{\bbT^d}
			\bigl[\mu\nabla_{\mcE}\bu_h:\nabla\bu
			+(\lambda+\mu)\divh\bu_h\div\bu\bigr]\,\dx\dt
			+e_{h,k}^{\mathrm{T}},
		\end{aligned}
		\label{E4-thermal-combined}
	\end{equation}
	where the combined consistency error is defined as
	\begin{align*}
		e_{h,k}^{\mathrm{T}}
		:=-\mathbf e_{h,k}^{m}(\bu)
		+e_{h,k}^{R}(|\bu|^2/2)
		+e_{h,k}^{Q}(|\bu|^2/2)
		-e_{h,k}^{R}(H_R)-e_{h,k}^{Q}(H_Q).
	\end{align*}
	Taking into account Assumption~\ref{A1-SRS}, all test functions are $C^3$.
	In view of Theorem~\ref{L3-endpoint}, it holds
	\[
	|e_{h,k}^{\mathrm{T}}|
	\leq C\bigl(h^{1/2}+\Delta t^{1/2}\bigr).
	\]

	We now simplify the volume terms in \eqref{E4-thermal-combined}.
	Firstly, differentiating \eqref{E1-EIH} gives
	\[
	p_R=RH_{RR}+QH_{RQ},\qquad
	p_Q=RH_{RQ}+QH_{QQ},\qquad
	\nabla p=R\nabla H_R+Q\nabla H_Q.
	\]
	For the last four terms, the strong continuity equations read
	$(\partial_t+\bu\cdot\nabla)R=-R\div\bu$ and
	$(\partial_t+\bu\cdot\nabla)Q=-Q\div\bu$.
	Hence,
	\begin{equation}
		\begin{aligned}
			(\partial_t+\bu\cdot\nabla)H_R
			&=-(RH_{RR}+QH_{RQ})\div\bu=-p_R\div\bu,\\
			(\partial_t+\bu\cdot\nabla)H_Q
			&=-(RH_{RQ}+QH_{QQ})\div\bu=-p_Q\div\bu,\\
			\int_{\bbT^d}\partial_t p\,\dx
			&=-\int_{\bbT^d}\bigl[\bu\cdot\nabla p+(Rp_R+Qp_Q)\div\bu\bigr]\,\dx
			=\int_{\bbT^d}(p-Rp_R-Qp_Q)\div\bu\,\dx.
		\end{aligned}
		\label{E4-strong-identities}
	\end{equation}
	Since
	$\partial_t+\bu_h\cdot\nabla
	=\partial_t+\bu\cdot\nabla+(\bu_h-\bu)\cdot\nabla$,
	combining the above identities gives
	\begin{equation}
		\begin{aligned}
			&\int_{\bbT^d}\bigl[-p_h\div\bu+\partial_t p
			-R_h(\partial_t+\bu_h\cdot\nabla)H_R
			-Q_h(\partial_t+\bu_h\cdot\nabla)H_Q\bigr]\,\dx\\
			&\quad=-\int_{\bbT^d}
			\bigl[p_h-p-p_R(R_h-R)-p_Q(Q_h-Q)\bigr]\div\bu\,\dx\\
			&\qquad -\int_{\bbT^d}(\bu_h-\bu)\cdot(R_h\nabla H_R+Q_h\nabla H_Q)\,\dx.
		\end{aligned}
		\label{E4-thermal-pressure}
	\end{equation}

	Next, the four velocity terms in \eqref{E4-thermal-combined} combine to
	$
	\vrho_h(\bu-\bu_h)\cdot(\partial_t\bu+\bu_h\cdot\nabla\bu).
	$
	Using the velocity equation
	\[
	\partial_t\bu+\bu\cdot\nabla\bu
	=\frac{\div\bS(\nabla\bu)-\nabla p}{\vrho},
	\]
	we obtain
	\begin{align*}
		&\vrho_h(\bu-\bu_h)\cdot(\partial_t\bu+\bu_h\cdot\nabla\bu)\\
		&\quad =-\vrho_h((\bu_h-\bu)\otimes(\bu_h-\bu)):\nabla\bu\\
		&\qquad -\frac{\vrho_h}{\vrho}(\bu_h-\bu)\cdot\div\bS(\nabla\bu)
		+\frac{\vrho_h}{\vrho}(\bu_h-\bu)\cdot\nabla p.
	\end{align*}
	Using $\nabla p=R\nabla H_R+Q\nabla H_Q$, we combine the last term above
	with the integrand of the last integral in \eqref{E4-thermal-pressure} to obtain
	\begin{align*}
		&\frac{\vrho_h}{\vrho}(\bu_h-\bu)\cdot\nabla p
		-(\bu_h-\bu)\cdot(R_h\nabla H_R+Q_h\nabla H_Q)\\
		&\quad=\left(\frac{\vrho_h-\vrho}{\vrho}R-(R_h-R)\right)
		(\bu_h-\bu)\cdot\nabla H_R
		+\left(\frac{\vrho_h-\vrho}{\vrho}Q-(Q_h-Q)\right)
		(\bu_h-\bu)\cdot\nabla H_Q.
	\end{align*}

	These identities show that \eqref{E4-thermal-combined} reduces to
	\begin{equation}
		\begin{aligned}
			&\mathcal E_h^{\mathrm{T}}(\tau)
			+\int_0^\tau\int_{\bbT^d}
			\bigl[\mu|\nabla_{\mcE}\bu_h|^2+(\lambda+\mu)|\divh\bu_h|^2\bigr]\,\dx\dt\\
			&\quad\leq\mathcal E_h^{\mathrm{T}}(0)
			+\int_0^\tau\overline{\mathcal R}_h(t)\,\dt\\
			&\qquad +\int_0^\tau\int_{\bbT^d}
			\bigl[\mu\nabla_{\mcE}\bu_h:\nabla\bu
			+(\lambda+\mu)\divh\bu_h\div\bu-(\bu_h-\bu)\cdot\div\bS(\nabla\bu)\bigr]\,\dx\dt +e_{h,k}^{\mathrm{T}}.
		\end{aligned}
		\label{E4-thermal-reduced}
	\end{equation}

	It remains to treat the viscous terms.
	We move all viscous contributions in \eqref{E4-thermal-reduced}
	to the left and rewrite them as
	\begin{equation}
		\begin{aligned}
			&\int_0^\tau\int_{\bbT^d}
			\biggl[\mu|\nabla_{\mcE}\bu_h|^2
			+(\lambda+\mu)|\divh\bu_h|^2
			-\mu\nabla_{\mcE}\bu_h:\nabla\bu\\
			&\hspace{3cm}-(\lambda+\mu)\divh\bu_h\div\bu
			+(\bu_h-\bu)\cdot\div\bS(\nabla\bu)\biggr]\,\dx\dt
			=\mathcal D_h(\tau)+\delta_{h},
		\end{aligned}
		\label{E4-visc-rewrite}
	\end{equation}
	where
	\begin{equation}
		\begin{aligned}
			\delta_{h}:=\int_0^\tau\int_{\bbT^d}
			\bu_h\cdot\div\bS(\nabla\bu)\,\dx\dt
			+\int_0^\tau\int_{\bbT^d}
			\bigl[\mu\nabla_{\mcE}\bu_h:\nabla\bu
			+(\lambda+\mu)\divh\bu_h\div\bu\bigr]\,\dx\dt.
		\end{aligned}
		\label{E4-visc-residual}
	\end{equation}
	We next estimate $\delta_{h}$ by using
	$\div\bS(\nabla\bu)=\mu\Delta\bu+(\lambda+\mu)\nabla\div\bu$.
	For the Laplacian contribution, introducing $\Pim\bu$ and using
	\eqref{E2-ibp-laplace} gives
	\begin{equation}
		\begin{aligned}
			&\int_{\bbT^d}
			\bigl[\bu_h\cdot\Delta\bu+\nabla_{\mcE}\bu_h:\nabla\bu\bigr]\,\dx\\
			&\quad =\int_{\bbT^d}\bu_h\cdot
			\bigl[\Delta\bu-\Delta_h(\Pim\bu)\bigr]\,\dx
			+\int_{\bbT^d}\nabla_{\mcE}\bu_h:
			\bigl[\nabla\bu-\nabla_{\mcE}(\Pim\bu)\bigr]\,\dx.
		\end{aligned}
		\label{E4-laplace-projection-defect}
	\end{equation}
	Applying Cauchy--Schwarz inequality and
	\eqref{E2-gradient-consistency}, \eqref{E2-laplace-consistency}
	to \eqref{E4-laplace-projection-defect}, we obtain
	\[
	\left|\int_{\bbT^d}
	\bigl[\bu_h\cdot\Delta\bu+\nabla_{\mcE}\bu_h:\nabla\bu\bigr]\,\dx\right|
	\leq Ch\bigl(\|\bu_h\|_{L^2}\|\bu\|_{C^3}
	+\|\nabla_{\mcE}\bu_h\|_{L^2}\|\bu\|_{C^2}\bigr).
	\]

	Similarly, \eqref{E2-ibp-gradient} and \eqref{E2-ibp-divergence} give
	\begin{equation}
		\begin{aligned}
			&\int_{\bbT^d}
			\bigl[\bu_h\cdot\nabla\div\bu+\divh\bu_h\div\bu\bigr]\,\dx\\
			&=\int_{\bbT^d}\bu_h\cdot
			\bigl[\nabla\div\bu-\nablah\Pim(\div\bu)\bigr]\,\dx\\
			&\qquad+\int_{\bbT^d}\bu_h\cdot\nablah
			\bigl[\Pim(\div\bu)-\divh(\Pim\bu)\bigr]\,\dx
			+\int_{\bbT^d}\divh\bu_h
			\bigl[\div\bu-\divh(\Pim\bu)\bigr]\,\dx\\
			&=\int_{\bbT^d}\bu_h\cdot
			\bigl[\nabla\div\bu-\nablah\Pim(\div\bu)\bigr]\,\dx\\
			&\qquad-\int_{\bbT^d}\divh\bu_h
			\bigl[\Pim(\div\bu)-\divh(\Pim\bu)\bigr]\,\dx
			+\int_{\bbT^d}\divh\bu_h
			\bigl[\div\bu-\divh(\Pim\bu)\bigr]\,\dx.
		\end{aligned}
		\label{E4-divergence-projection-defect}
	\end{equation}
	Applying \eqref{E2-gradient-consistency} with $\phi=\div\bu$,
	\eqref{E2-divergence-consistency}, and Cauchy--Schwarz inequality to
	\eqref{E4-divergence-projection-defect}, we obtain
	\[
	\left|\int_{\bbT^d}
	\bigl[\bu_h\cdot\nabla\div\bu+\divh\bu_h\div\bu\bigr]\,\dx\right|
	\leq Ch\bigl(\|\bu_h\|_{L^2}\|\bu\|_{C^3}
	+\|\divh\bu_h\|_{L^2}\|\bu\|_{C^2}\bigr).
	\]
	Integrating these two estimates in time and applying the a priori velocity bounds yields
	\begin{equation}
		|\delta_{h}|
		\leq Ch\bigl(\|\nabla_{\mcE}\bu_h\|_{L^1(0,T;L^2)}
		+\|\divh\bu_h\|_{L^1(0,T;L^2)}
		+\|\bu_h\|_{L^1(0,T;L^2)}\bigr)\|\bu\|_{C^3}
		\leq Ch.
		\label{E4-visc-defect}
	\end{equation}
	Substituting \eqref{E4-visc-rewrite} into
	\eqref{E4-thermal-reduced} therefore gives
	\[
	\mathcal E_h^{\mathrm{T}}(\tau)+\mathcal D_h(\tau)
	\leq\mathcal E_h^{\mathrm{T}}(0)
	+\int_0^\tau\overline{\mathcal R}_h(t)\,\dt
	+e_{h,k}^{\mathrm{T}}-\delta_{h}.
	\]
	Estimate \eqref{E4-visc-defect} and the estimates for
	$e_{h,k}^{\mathrm{T}}$ yield \eqref{E4-thermal-ineq}. This completes the proof.
\end{proof}

For $z_h,z\geq0$, the logarithmic relative entropy can be expanded as
\begin{align*}
	K_a(z_h\mid z)
	&=K_a(z_h)-K_a(z)-K_a'(z)(z_h-z)\\
	&=K_a(z_h)-z_hK_a'(z)+\bigl[zK_a'(z)-K_a(z)\bigr].
\end{align*}
We define
\begin{equation}
	P_a(z):=z K_a'(z)-K_a(z)=z+a-a\log(z+a)
	\label{E4-Pa}
\end{equation}
and set
\[
P_a(z_h\mid z):=P_a(z_h)-P_a(z)-P_a'(z)(z_h-z).
\]

\begin{Lemma}[Kullback relative entropy]
	\label{L4-KL}
	For every $k=1,\ldots,N_T$, it holds
	\begin{equation}
		\mathcal E_{a,h}^{\mathrm{K}}(t^k)
		\leq\mathcal E_{a,h}^{\mathrm{K}}(0)
		+\int_0^{t^k}\mathcal R_{a,h}^{K}(t)\,\dt
		+C\bigl(h^{1/2}+\Delta t^{1/2}\bigr),
		\label{E4-KL-ineq}
	\end{equation}
	where
	\begin{align}
		\mathcal R_{a,h}^{K}:={}&
		-\int_{\bbT^d}(\bu_h-\bu)\cdot\bigl[
		(R_h-R)\nabla\log(R+a)+(Q_h-Q)\nabla\log(Q+a)\bigr]\,\dx
		\notag\\
		&-\int_{\bbT^d}\bigl[P_a(R_h)-P_a(R)+P_a(Q_h)-P_a(Q)\bigr]
		(\divh\bu_h-\div\bu)\,\dx\notag\\
		&-\int_{\bbT^d}\bigl[P_a(R_h\mid R)+P_a(Q_h\mid Q)\bigr]\div\bu\,\dx.
		\label{E4-KL-rem}
	\end{align}
\end{Lemma}
\begin{proof}
	Using \eqref{E4-Pa}, we obtain
	\begin{equation}
		\begin{aligned}
			\mathcal E_{a,h}^{\mathrm{K}}(t)
			={}&\int_{\bbT^d}\bigl[K_a(R_h)+K_a(Q_h)\bigr](t)\,\dx-\int_{\bbT^d}\bigl[R_hK_a'(R)+Q_hK_a'(Q)\bigr](t)\,\dx\\
			&\quad +\int_{\bbT^d}\bigl[P_a(R)+P_a(Q)\bigr](t)\,\dx.
		\end{aligned}
		\label{E4-KL-expanded}
	\end{equation}

	We treat the three integrals in this expression in order.
	For the first integral in \eqref{E4-KL-expanded}, we take $B(R,Q)=K_a(R)+K_a(Q)$ and $\phi_h=1$
	in Lemma~\ref{L3-RCE}. Observe that
	\[
	K_a'(z)=\log(z+a),\qquad K_a''(z)=\frac1{z+a}>0,
	\qquad P_a'(z)=zK_a''(z)=\frac{z}{z+a},
	\]
	$B$ is smooth and convex on $[0,\infty)^2$, and
	\[
	R_h\partial_RB(R_h,Q_h)+Q_h\partial_QB(R_h,Q_h)-B(R_h,Q_h)
	=P_a(R_h)+P_a(Q_h).
	\]
	The temporal and spatial Taylor remainders in \eqref{E3-RCE} are nonnegative.
	Multiplying by $\Delta t$ and summing gives
	\begin{equation}
		\begin{aligned}
			\left[\int_{\bbT^d}\bigl[K_a(R_h)+K_a(Q_h)\bigr]\,\dx\right]_0^\tau
			\leq-\int_0^\tau\int_{\bbT^d}
			\bigl[P_a(R_h)+P_a(Q_h)\bigr]\divh\bu_h\,\dx\dt.
		\end{aligned}
		\label{E4-log-renormalized}
	\end{equation}

	For the second integral in \eqref{E4-KL-expanded}, we use
	$\vphi=K_a'(R)=\log(R+a)$ and $\vphi=K_a'(Q)=\log(Q+a)$ in the
	consistency formulas \eqref{E3-ECR}--\eqref{E3-ECQ} for $R_h$ and $Q_h$,
	respectively. Adding the identities together gives
	\begin{align*}
		&-\left[\int_{\bbT^d}
		\bigl[R_hK_a'(R)+Q_hK_a'(Q)\bigr]\,\dx\right]_0^\tau\\
		&\quad =-\int_0^\tau\int_{\bbT^d}
		\bigl[R_h(\partial_t+\bu_h\cdot\nabla)K_a'(R)
		+Q_h(\partial_t+\bu_h\cdot\nabla)K_a'(Q)\bigr]\,\dx\dt
		+e_{h,k}^{\mathrm{K}},
	\end{align*}
	where
	\[
	e_{h,k}^{\mathrm{K}}
	:=-e_{h,k}^{R}(K_a'(R))
	-e_{h,k}^{Q}(K_a'(Q)), \qquad
	|e_{h,k}^{\mathrm{K}}|  \leq C\bigl(h^{1/2}+(\Delta t)^{1/2}\bigr).
	\]
	To simplify the volume terms, the continuity equations imply
	\begin{align*}
		(\partial_t+\bu_h\cdot\nabla)K_a'(R)
		&=(\bu_h-\bu)\cdot\nabla K_a'(R)-P_a'(R)\div\bu,\\*
		(\partial_t+\bu_h\cdot\nabla)K_a'(Q)
		&=(\bu_h-\bu)\cdot\nabla K_a'(Q)-P_a'(Q)\div\bu.
	\end{align*}
	Consequently,
	\begin{align*}
		&-\left[\int_{\bbT^d}
		\bigl[R_hK_a'(R)+Q_hK_a'(Q)\bigr]\,\dx\right]_0^\tau\\
		&\quad=\int_0^\tau\int_{\bbT^d}
		\biggl[-(\bu_h-\bu)\cdot
		\bigl[R_h\nabla K_a'(R)+Q_h\nabla K_a'(Q)\bigr]\\
		&\qquad +\bigl[R_hP_a'(R)+Q_hP_a'(Q)\bigr]\div\bu\biggr]\,\dx\dt
		+e_{h,k}^{\mathrm{K}}.
	\end{align*}

	For the third integral in \eqref{E4-KL-expanded}, the
	continuity equations also give
	\begin{align*}
		\partial_tP_a(R)+\div(P_a(R)\bu)
		&=\bigl[P_a(R)-RP_a'(R)\bigr]\div\bu,\\
		\partial_tP_a(Q)+\div(P_a(Q)\bu)
		&=\bigl[P_a(Q)-QP_a'(Q)\bigr]\div\bu.
	\end{align*}
	Integrating in space and time yields
	\begin{align*}
		\left[\int_{\bbT^d}\bigl[P_a(R)+P_a(Q)\bigr]\,\dx\right]_0^\tau
		=\int_0^\tau\int_{\bbT^d}
		\bigl[P_a(R)+P_a(Q)-RP_a'(R)-QP_a'(Q)\bigr]\div\bu\,\dx\dt.
	\end{align*}
	Combining these three contributions according to
	\eqref{E4-KL-expanded}, we obtain
	\begin{equation}
		\begin{aligned}
			&\mathcal E_{a,h}^{\mathrm{K}}(\tau)
			-\mathcal E_{a,h}^{\mathrm{K}}(0)\\
			&\quad\leq\int_0^\tau\int_{\bbT^d}
			\biggl\{-\bigl[P_a(R_h)+P_a(Q_h)\bigr]\divh\bu_h\\
			&\qquad -(\bu_h-\bu)\cdot
			\bigl[R_h\nabla K_a'(R)+Q_h\nabla K_a'(Q)\bigr]\\
			&\qquad
			+\bigl[P_a(R)+P_a(Q)+(R_h-R)P_a'(R)+(Q_h-Q)P_a'(Q)\bigr]
			\div\bu\biggr\}\,\dx\dt
			+e_{h,k}^{\mathrm{K}}.
		\end{aligned}
		\label{E4-KL-combined}
	\end{equation}

	\begin{samepage}
		To recover the relative quantities in \eqref{E4-KL-rem}, we use
		$\nabla P_a(R)=R\nabla K_a'(R)$ and
		$\nabla P_a(Q)=Q\nabla K_a'(Q)$ to write
		\begin{align*}
			&-(\bu_h-\bu)\cdot
			\bigl[R_h\nabla K_a'(R)+Q_h\nabla K_a'(Q)\bigr]\\
			&\quad =-(\bu_h-\bu)\cdot
			\bigl[(R_h-R)\nabla\log(R+a)+(Q_h-Q)\nabla\log(Q+a)\bigr]\\
			&\qquad -(\bu_h-\bu)\cdot\nabla\bigl[P_a(R)+P_a(Q)\bigr].
		\end{align*}
	\end{samepage}
	Applying \eqref{E2-ibp-defect} with $\phi=P_a(R)+P_a(Q)$ and
	using integration by parts for $\bu$ gives
	\[
	\begin{aligned}
		&-\int_0^\tau\int_{\bbT^d}(\bu_h-\bu)\cdot
		\nabla\bigl[P_a(R)+P_a(Q)\bigr]\,\dx\dt\\
		&\quad =\int_0^\tau\int_{\bbT^d}
		\bigl[P_a(R)+P_a(Q)\bigr](\divh\bu_h-\div\bu)\,\dx\dt
		+\mathfrak e_{h,k}^{\mathrm{K}},\\
		&|\mathfrak e_{h,k}^{\mathrm{K}}|
		\leq Ch\int_0^\tau\|\bu_h\|_{L^2}
		\|P_a(R)+P_a(Q)\|_{C^2}\,\dt\leq Ch.
	\end{aligned}
	\]

	Finally, the divergence terms associated with $R$ combine as
	\begin{align*}
		&-P_a(R_h)\divh\bu_h
		+\bigl[P_a(R)+(R_h-R)P_a'(R)\bigr]\div\bu
		+P_a(R)(\divh\bu_h-\div\bu)\\
		&\quad=-\bigl[P_a(R_h)-P_a(R)\bigr]
		(\divh\bu_h-\div\bu)
		-P_a(R_h\mid R)\div\bu.
	\end{align*}
	The same identity holds with $Q_h,Q$ in place of $R_h,R$.
	Substituting these relations into \eqref{E4-KL-combined} gives
	\[
	\mathcal E_{a,h}^{\mathrm{K}}(\tau)
	\leq\mathcal E_{a,h}^{\mathrm{K}}(0)
	+\int_0^\tau\mathcal R_{a,h}^{K}(t)\,\dt
	+e_{h,k}^{\mathrm{K}}+\mathfrak e_{h,k}^{\mathrm{K}},
	\]
	with
	\[
	|e_{h,k}^{\mathrm{K}}|
	+|\mathfrak e_{h,k}^{\mathrm{K}}|
	\leq C\bigl(h^{1/2}+\Delta t^{1/2}\bigr),
	\]
	uniformly in  $k$ and $h \approx \Delta t \searrow 0 $. This finishes the proof.
\end{proof}

\subsection{Proof of Theorem~\ref{T4-error}}

\begin{proof}
	We directly obtain the following estimates for the five terms in \eqref{E4-thermal-rem}:
	\begin{align*}
		&\left|\int_{\bbT^d}\vrho_h(\bu_h-\bu)\otimes(\bu_h-\bu):\nabla\bu\,\dx\right|
		\leq C\|\bu_h-\bu\|_{L^2}^2,\\
		&\left|\int_{\bbT^d}
		\bigl[p_h-p-\partial_Rp(R,Q)(R_h-R)-\partial_Qp(R,Q)(Q_h-Q)\bigr]
		\div\bu\,\dx\right|\\
		&\qquad \leq C\bigl(\|R_h-R\|_{L^2}^2+\|Q_h-Q\|_{L^2}^2\bigr),\\
		&\left|\int_{\bbT^d}\frac{\vrho_h-\vrho}{\vrho}
		(\bu_h-\bu)\cdot\div\bS(\nabla\bu)\,\dx\right|\\
		&\qquad \leq C\bigl(\|R_h-R\|_{L^2}+\|Q_h-Q\|_{L^2}\bigr)
		\|\bu_h-\bu\|_{L^2},\\
		&\left|\int_{\bbT^d}
		\left(\frac{\vrho_h-\vrho}{\vrho}R-(R_h-R)\right)
		(\bu_h-\bu)\cdot\nabla\partial_RH(R,Q)\,\dx\right|\\
		&\qquad \leq C\bigl(\|R_h-R\|_{L^2}+\|Q_h-Q\|_{L^2}\bigr)
		\|\bu_h-\bu\|_{L^2},\\
		&\left|\int_{\bbT^d}
		\left(\frac{\vrho_h-\vrho}{\vrho}Q-(Q_h-Q)\right)
		(\bu_h-\bu)\cdot\nabla\partial_QH(R,Q)\,\dx\right|\\
		&\qquad \leq C\bigl(\|R_h-R\|_{L^2}+\|Q_h-Q\|_{L^2}\bigr)
		\|\bu_h-\bu\|_{L^2}.
	\end{align*}
	Hence, by Lemma~\ref{L4-coercivity} and Young's inequality,
	\begin{equation}
		|\overline{\mathcal R}_h(t)|\leq C\mathcal E_{a,h}(t).
		\label{E4-thermal-rem-bound}
	\end{equation}

	Similarly, the three
	terms in \eqref{E4-KL-rem} satisfy, for every $\varepsilon>0$,
	\begin{align*}
		&\left|\int_{\bbT^d}(\bu_h-\bu)\cdot
		\bigl[(R_h-R)\nabla\log(R+a)+(Q_h-Q)\nabla\log(Q+a)\bigr]\,\dx\right| \\
		&\qquad \qquad \qquad \qquad  \leq C\bigl(\|R_h-R\|_{L^2}+\|Q_h-Q\|_{L^2}\bigr)
		\|\bu_h-\bu\|_{L^2},\\
		&\left|\int_{\bbT^d}
		\bigl[P_a(R_h)-P_a(R)+P_a(Q_h)-P_a(Q)\bigr]
		(\divh\bu_h-\div\bu)\,\dx\right|\\
		&\qquad \qquad \qquad \qquad \leq C_\varepsilon
		\bigl(\|R_h-R\|_{L^2}^2+\|Q_h-Q\|_{L^2}^2\bigr)
		+\varepsilon\|\divh\bu_h-\div\bu\|_{L^2}^2,\\
		&\left|\int_{\bbT^d}
		\bigl[P_a(R_h\mid R)+P_a(Q_h\mid Q)\bigr]\div\bu\,\dx\right|
		\leq C\bigl(\|R_h-R\|_{L^2}^2+\|Q_h-Q\|_{L^2}^2\bigr).
	\end{align*}
	Lemma~\ref{L4-coercivity} therefore gives
	\begin{equation}
		|\mathcal R_{a,h}^{K}(t)|
		\leq C_\varepsilon\mathcal E_{a,h}(t)
		+\varepsilon\|\divh\bu_h-\div\bu\|_{L^2}^2.
		\label{E4-KL-Young}
	\end{equation}

	By \eqref{E2-divergence-error}, for sufficiently small $\varepsilon$,
	the divergence error in \eqref{E4-KL-Young} is absorbed into $\mathcal D_h$.
	Combining Lemmas~\ref{L4-thermal} and~\ref{L4-KL} yields
	\begin{equation}
		\mathcal E_{a,h}(t^k)+\frac12\mathcal D_h(t^k)
		\leq\mathcal E_{a,h}(0)+Ch^{1/2}
		+C\int_0^{t^k}\mathcal E_{a,h}(t)\,\dt.
		\label{E4-Gronwall-input}
	\end{equation}

	Since the numerical solution is constant on $(t^{k-1},t^k]$,
	\begin{equation}
		\mathcal E_{a,h}(t)
		\leq C\mathcal E_{a,h}(t^k)+C\Delta t^2,
		\qquad t\in(t^{k-1},t^k].
		\label{E4-time-comparison}
	\end{equation}
	Integrating over the time intervals and inserting this bound into
	\eqref{E4-Gronwall-input}, we obtain
	\[
	\mathcal E_{a,h}(t^k)
	\leq\mathcal E_{a,h}(0)+Ch^{1/2}
	+C\Delta t\sum_{n=1}^k\mathcal E_{a,h}(t^n).
	\]
	Application of the discrete Gr{o}nwall inequality gives $\max_k\mathcal E_{a,h}(t^k)\leq C(\mathcal E_{a,h}(0)+h^{1/2})$.
	Then \eqref{E4-time-comparison} yields the relative entropy bounds  at any time $0 \leq t \ T$,
	and \eqref{E4-Gronwall-input} with $k=N_T$ controls the dissipation.
	Consequently,
	\begin{equation}
		\sup_{0\leq t\leq T}\mathcal E_{a,h}(t)
		+\mathcal D_h(T)
		\leq C\left(\mathcal E_{a,h}(0)+h^{1/2}\right).
		\label{E4-main-error}
	\end{equation}

	Finally, \eqref{E2-projection-error}, the prescribed initial data, the smoothness of
	$(R_0,Q_0,\bu_0)$, and $\vrho_0\geq c>0$ give
	$\|R_h^0-R_0\|_{L^2}+\|Q_h^0-Q_0\|_{L^2}
	+\|\bu_h^0-\bu_0\|_{L^2}\leq Ch$.
	Thus Lemma~\ref{L4-coercivity} yields
	$\mathcal E_{a,h}(0)\leq Ch^2$.
	Substituting this into \eqref{E4-main-error}, using
	\eqref{E4-equivalence}, \eqref{E4-physical-control},
	\eqref{E4-Dh}, and \eqref{E2-divergence-error}, and taking square roots
	proves \eqref{E4-L2-rate}--\eqref{E4-gradient-rate}.
	In particular, the relative entropy satisfies
	\begin{equation}
		\sup_{0\leq t\leq T}\mathcal E_{a,h}(t)
		=\sup_{0\leq t\leq T}
		\bigl(\mathcal E_h^{\mathrm{T}}(t)+\mathcal E_{a,h}^{\mathrm{K}}(t)\bigr)
		\leq C\bigl(h^{1/2}+(\Delta t)^{1/2}\bigr).
		\label{E4-relative-entropy-rate}
	\end{equation}
	This completes the proof of Theorem~\ref{T4-error}.
\end{proof}

\section{Numerical experiments}
\label{S6-numerics}

In this section, we present two numerical tests for the two-fluid system~\eqref{E1-RFS}.
In both tests we set $(\gamma^+,\gamma^-)=(4,2)$,
$\mu=10^{-2}$ and $\lambda=0$. The algebraic closure~\eqref{E1-IZ}--\eqref{E1-RPV}
then gives
\[
Z=\frac{R+\sqrt{R^2+4Q}}{2},\qquad \alpha=\frac{R}{Z},\qquad
(\vrho_+,\vrho_-)=(Z,Z^2),\qquad p=Z^4.
\]
On a uniform $N\times N$ mesh $\mcT$ with mesh parameter $h$,
we initialize the numerical solution in each cell $K\in\mcT$ by
\[
\begin{aligned}
	R_K^0&=\frac{1}{|K|}\int_K R_0(x)\,\dx,&\qquad
	Q_K^0&=\frac{1}{|K|}\int_K Q_0(x)\,\dx,\\
	\vm_K^0&=\frac{1}{|K|}\int_K \vm_0(x)\,\dx,&\qquad
	\bu_K^0&=\frac{\vm_K^0}{R_K^0+Q_K^0}.
\end{aligned}
\]
For the numerical flux~\eqref{E2-VUF}, we set $\theta=1$.
We use the forward Euler method for time integration.

In the error formulas below, $(R,Q,\bu)$ denotes the reference solution.
Let $0=t^0<\cdots<t^{N_T}=T$ be the time nodes.
The maximum spatial $L^2$ error over the time interval is
\begin{equation}
	e_v(h):=\max_{0\leq k\leq N_T}\|v_h^k-v(t^k,\cdot)\|_{L^2(\bbT^2)}
	=\max_{0\leq k\leq N_T}
	\left(\sum_{K\in\mcT}\int_K |v_K^k-v(t^k,x)|^2\,\dx\right)^{1/2},
	\label{E6-state-errors}
\end{equation}
where $v(t^k,\cdot)$ stands for a component of the exact solution and the corresponding finite volume solution.
With $\bu_h(t)=\bu_h^k$ on $[t^k,t^{k+1})$, the $L^2((0,T)\times\bbT^2)$ errors
in the discrete velocity gradient $\nabla_{\mcE}\bu_h$ and divergence $\divh\bu_h$ are
\begin{align*}
	e_{\nabla\bu}(h)
	&:=\left(\sum_{k=0}^{N_T-1}\int_{t^k}^{t^{k+1}}
	\sum_{i=1}^{2}\sum_{\sigma\in\mcE_i}\int_{D_\sigma}
	\left|\frac{\jump{\bu_h^k}_\sigma}{d_\sigma}-\partial_{x_i}\bu(t,x)\right|^2
	\,\dx\,\dt\right)^{1/2},\\
	e_{\div\bu}(h)
	&:=\left(\sum_{k=0}^{N_T-1}\int_{t^k}^{t^{k+1}}
	\sum_{K\in\mcT}\int_K
	\left|(\divh\bu_h^k)_K-\div\bu(t,x)\right|^2\,\dx\,\dt\right)^{1/2}.
\end{align*}
For the two parts of the relative entropy, we use \eqref{E4-Eth},
\eqref{E4-phase-H} and~\eqref{E4-KL}, with shift $a=1$ in the Kullback entropy.
Thus, $K_1(z\mid r)=(z+1)\log\frac{z+1}{r+1}-z+r$. Consequently,
\begin{align*}
	\mathcal E_h^{\mathrm{T}}(t^k)
	&=\sum_{K\in\mcT}\int_K\biggl[
	\tfrac12\vrho_K^k|\bu_K^k-\bu|^2
	+\alpha_K^k H_+(\vrho_{+,K}^k\mid\vrho_+)\\
	&\qquad +(1-\alpha_K^k)H_-(\vrho_{-,K}^k\mid\vrho_-)\biggr]\,\dx,\\
	\mathcal E_{1,h}^{\mathrm{K}}(t^k)
	&=\sum_{K\in\mcT}\int_K
	\bigl[K_1(R_K^k\mid R)+K_1(Q_K^k\mid Q)\bigr]\,\dx.
\end{align*}
In what follows, we consider the discrete $L^\infty$-norm in time of the corresponding parts of the relative entropies,
\[
e_{\mathrm{T}}(h):=\max_{0\leq k\leq N_T}\mathcal E_h^{\mathrm{T}}(t^k),
\qquad
e_{\mathrm{K}}(h):=\max_{0\leq k\leq N_T}\mathcal E_{1,h}^{\mathrm{K}}(t^k).
\]
For each error $e(h)$ defined above, the experimental order of convergence (EOC)
under refinement from mesh parameter $h_{\mathrm c}$ to $h_{\mathrm f}=h_{\mathrm c}/2$ is
\[
\mathrm{EOC}
=\log_2\!\left(\frac{e(h_{\mathrm c})}{e(h_{\mathrm f})}\right).
\]

\Needspace{10\baselineskip}
\subsection{Periodic advection}\label{S6-advection}

The first test is a two-dimensional advection problem similar to the one-dimensional
convergence test of Panchal, Bryngelson and Menon~\cite{PBM23}. We take
$\bbT=[0,1]$, so $h=1/N$. On the five meshes with $N=64$, $128$,
$256$, $512$ and $1024$, we advance to $T=1$ with $\Dt=0.1h$. The initial data are
\[
\begin{aligned}
	\alpha_0(x)&=\tfrac12+\tfrac14\sin(2\pi x_1)\sin(2\pi x_2),&
	\bu_0(x)&=(1,1),\\
	R_0(x)&=1+\tfrac12\sin(2\pi x_1)\sin(2\pi x_2),&
	(\vrho_+(0,x),\vrho_-(0,x))&=(2,4),\\
	Q_0(x)&=2-\sin(2\pi x_1)\sin(2\pi x_2),&
	p(R_0,Q_0)&=16,\\
	\vm_0(x)&=\bigl(3-\tfrac12\sin(2\pi x_1)\sin(2\pi x_2)\bigr)(1,1).
\end{aligned}
\]
Advecting the initial data by $\bu=(1,1)$ yields the exact solution
\begin{equation}
	\begin{aligned}
		\alpha(t,x)&=\tfrac12+\tfrac14\sin\bigl(2\pi(x_1-t)\bigr)\sin\bigl(2\pi(x_2-t)\bigr),&
		\bu(t,x)&=(1,1),\\
		R(t,x)&=1+\tfrac12\sin\bigl(2\pi(x_1-t)\bigr)\sin\bigl(2\pi(x_2-t)\bigr),&
		(\vrho_+(t,x),\vrho_-(t,x))&=(2,4),\\
		Q(t,x)&=2-\sin\bigl(2\pi(x_1-t)\bigr)\sin\bigl(2\pi(x_2-t)\bigr),&
		p(R,Q)&=16.
	\end{aligned}
	\label{E6-advection}
\end{equation}
The exact solution is periodic in time with a period $T=1$, and the exact solution at $t=1$ equals the initial data.

\begin{figure}[!htbp]
	\centering
	\subfloat[Partial mass $R_h$ at $t=0$.\label{F6-advection-R-initial}]{%
		\includegraphics[width=0.32\linewidth]{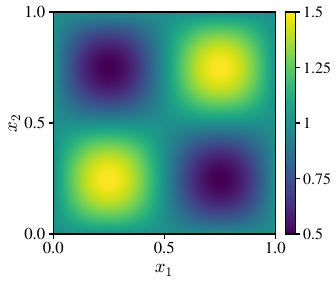}}\hfill
	\subfloat[Partial mass $Q_h$ at $t=0$.\label{F6-advection-Q-initial}]{%
		\includegraphics[width=0.32\linewidth]{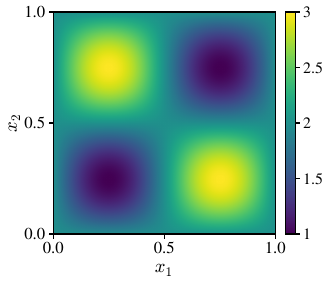}}\hfill
	\subfloat[Volume fraction $\alpha_h$ at $t=0$.\label{F6-advection-alpha-initial}]{%
		\includegraphics[width=0.32\linewidth]{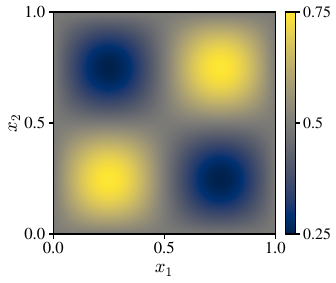}}
	\par\medskip
	\subfloat[Partial mass $R_h$ at $t=1$.\label{F6-advection-R-final}]{%
		\includegraphics[width=0.32\linewidth]{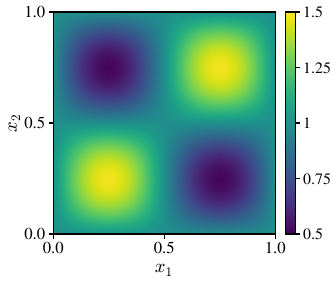}}\hfill
	\subfloat[Partial mass $Q_h$ at $t=1$.\label{F6-advection-Q-final}]{%
		\includegraphics[width=0.32\linewidth]{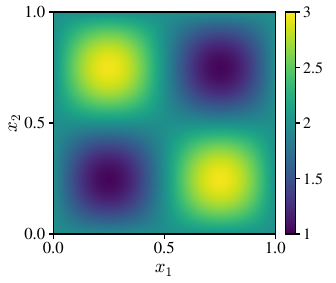}}\hfill
	\subfloat[Volume fraction $\alpha_h$ at $t=1$.\label{F6-advection-alpha-final}]{%
		\includegraphics[width=0.32\linewidth]{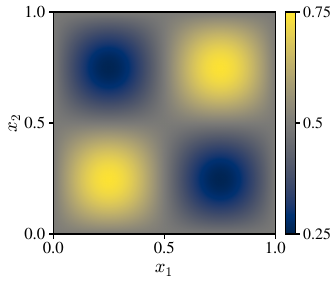}}
	\caption{Periodic advection on the $1024\times1024$ mesh at $t=0$ (top row) and $t=1$ (bottom row).}
	\label{F6-advection-fields}
\end{figure}

Figure~\ref{F6-advection-fields} shows the numerical solution at $t=0$ and $t=1$.
In the exact solution~\eqref{E6-advection}, the phase densities $\vrho_\pm$, the velocity $\bu$ and the pressure $p$ are constant.
The numerical scheme preserves these values to machine precision.
Consequently, $e_{\bu}$, $e_{\nabla\bu}$, $e_{\div\bu}$ and $e_{\mathrm{T}}$ are all close to zero, as shown in Table~\ref{T6-advection-errors}.
The errors in $R$, $Q$ and $\alpha$ are nevertheless nonzero and cannot be controlled by the thermodynamic relative entropy alone. We therefore need to use the Kullback relative entropy~\eqref{E4-KL}, whose values are presented as $e_{\mathrm{K}}$ in Table~\ref{T6-advection-errors}.
Between the two finest meshes ($N=512$ and $N=1024$), the experimental order of convergence
(EOC) is $0.977$ for each of $e_R$, $e_Q$ and $e_\alpha$, and $1.951$ for $e_{\mathrm{K}}$.
These observed rates exceed the exponents $1/4$ for the $L^2$ state errors in Theorem~\ref{T4-error} and $1/2$
for the relative entropy in~\eqref{E4-main-error}, respectively.
Indeed, the theoretical estimates hold in general and do not take into account the regularity of the exact solution.

\begin{table}[htbp]
	\centering
	\caption{Errors and experimental orders of convergence for periodic advection on~$N\times N$~meshes.}
	\label{T6-advection-errors}

	\setlength{\tabcolsep}{4pt}
	\begin{tabular*}{\linewidth}{@{\extracolsep{\fill}}r rr rr rr rr@{}}
		\toprule
		$N$ & $e_R$ & EOC & $e_Q$ & EOC & $e_\alpha$ & EOC & $e_{\mathrm{K}}$ & EOC \\
		\midrule
		64 & $1.139\times10^{-1}$ & --- & $2.277\times10^{-1}$ & --- & $5.693\times10^{-2}$ & --- & $1.239\times10^{-2}$ & --- \\
		128 & $6.461\times10^{-2}$ & $0.817$ & $1.292\times10^{-1}$ & $0.817$ & $3.231\times10^{-2}$ & $0.817$ & $4.014\times10^{-3}$ & $1.626$ \\
		256 & $3.445\times10^{-2}$ & $0.907$ & $6.890\times10^{-2}$ & $0.907$ & $1.723\times10^{-2}$ & $0.907$ & $1.146\times10^{-3}$ & $1.808$ \\
		512 & $1.779\times10^{-2}$ & $0.953$ & $3.559\times10^{-2}$ & $0.953$ & $8.896\times10^{-3}$ & $0.953$ & $3.065\times10^{-4}$ & $1.903$ \\
		1024 & $9.042\times10^{-3}$ & $0.977$ & $1.808\times10^{-2}$ & $0.977$ & $4.521\times10^{-3}$ & $0.977$ & $7.925\times10^{-5}$ & $1.951$ \\
		\midrule

		$N$ & $e_{\bu}$ & EOC & $e_{\nabla\bu}$ & EOC & $e_{\div\bu}$ & EOC & $e_{\mathrm{T}}$ & EOC \\
		\midrule
		64 & $5.013\times10^{-16}$ & --- & $3.787\times10^{-14}$ & --- & $2.066\times10^{-14}$ & --- & $7.966\times10^{-31}$ & --- \\
		128 & $9.280\times10^{-16}$ & --- & $6.934\times10^{-14}$ & --- & $3.662\times10^{-14}$ & --- & $1.721\times10^{-30}$ & --- \\
		256 & $7.359\times10^{-16}$ & --- & $1.159\times10^{-13}$ & --- & $5.701\times10^{-14}$ & --- & $1.121\times10^{-30}$ & --- \\
		512 & $4.303\times10^{-16}$ & --- & $1.752\times10^{-13}$ & --- & $7.861\times10^{-14}$ & --- & $4.828\times10^{-31}$ & --- \\
		1024 & $5.268\times10^{-16}$ & --- & $3.701\times10^{-13}$ & --- & $1.436\times10^{-13}$ & --- & $6.201\times10^{-31}$ & --- \\
		\bottomrule
	\end{tabular*}
\end{table}

\FloatBarrier

\Needspace{10\baselineskip}
\subsection{Periodic compression wave}\label{S6-compression}

For the second test we consider a compression wave on $\bbT^2$ with $\bbT=[-1,1]$,
and set $h=2/N$. The final time is taken to be $T=0.1$.
We compute numerical solutions on five $N\times N$ meshes with $N=64$, $128$,
$256$, $512$ and $1024$. The initial data are
\[
\begin{aligned}
	R_0(x)&=1+0.1\cos\bigl(\pi(x_1+x_2)\bigr),\\
	Q_0(x)&=2+0.1\sin\bigl(\pi(x_1+x_2)\bigr),\\
	\bu_0(x)&=\Bigl(1+0.1\sin\bigl(\pi(x_1+x_2)\bigr),\,
	1+0.1\cos\bigl(\pi(x_1+x_2)\bigr)\Bigr),\\
	\vm_0(x)&=(R_0+Q_0)\bu_0.
\end{aligned}
\]

\begin{figure}[!htbp]
	\centering
	\subfloat[Partial mass $R_h$ at $t=0$.\label{F6-compression-R-initial}]{%
		\includegraphics[width=0.32\linewidth]{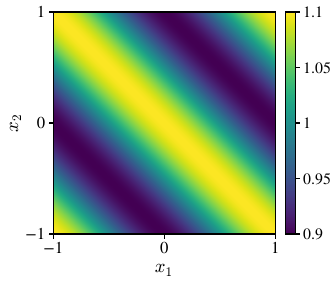}}\hfill
	\subfloat[Partial mass $Q_h$ at $t=0$.\label{F6-compression-Q-initial}]{%
		\includegraphics[width=0.32\linewidth]{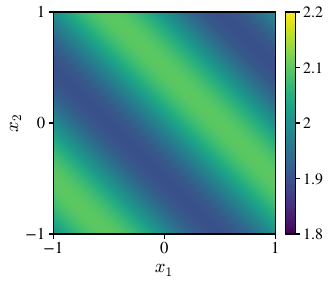}}\hfill
	\subfloat[Velocity $\bu_h$ at $t=0$.\label{F6-compression-velocity-initial}]{%
		\includegraphics[width=0.32\linewidth]{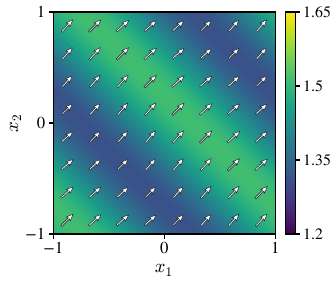}}
	\par\medskip
	\subfloat[Partial mass $R_h$ at $t=0.1$.\label{F6-compression-R-final}]{%
		\includegraphics[width=0.32\linewidth]{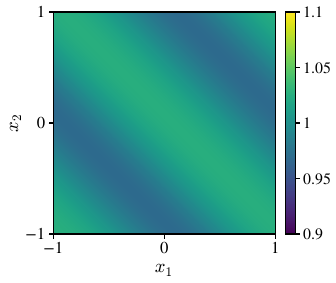}}\hfill
	\subfloat[Partial mass $Q_h$ at $t=0.1$.\label{F6-compression-Q-final}]{%
		\includegraphics[width=0.32\linewidth]{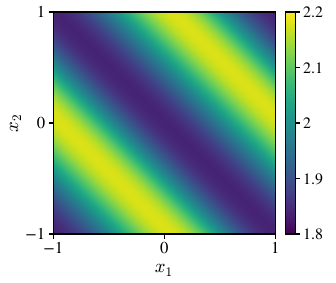}}\hfill
	\subfloat[Velocity $\bu_h$ at $t=0.1$.\label{F6-compression-velocity-final}]{%
		\includegraphics[width=0.32\linewidth]{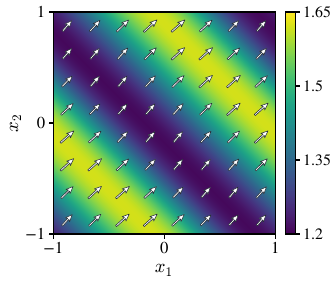}}
	\caption{Periodic compression wave on the $2048\times2048$ mesh at $t=0$ (top row) and $t=0.1$ (bottom row). In the velocity figures, arrows show the velocity $\bu_h$ and color shows its magnitude $|\bu_h|$.}
	\label{F6-compression-fields}
\end{figure}

The reference solution is computed on a $2048\times2048$.
Table~\ref{T6-compression-errors} reports all eight errors and their EOCs.
As described above, we observe that the viscous finite volume method has a first-order convergence rate for $R$, $Q$, $\alpha$, $\bu$, $\nabla \bu$ and a second-order convergence rate for relative entropies.
Figure~\ref{F6-compression-fields} illustrates the numerical approximation of the compression wave at the initial and final
times.

\begin{table}[htbp]
	\centering
	\caption{Errors and experimental orders of convergence for the periodic compression wave
		on~$N\times N$~meshes.}
	\label{T6-compression-errors}

	\setlength{\tabcolsep}{4pt}
	\begin{tabular*}{\linewidth}{@{\extracolsep{\fill}}r rr rr rr rr@{}}
		\toprule
		$N$ & $e_R$ & EOC & $e_Q$ & EOC & $e_\alpha$ & EOC & $e_{\bu}$ & EOC \\
		\midrule
		64 & $5.663\times10^{-3}$ & --- & $1.117\times10^{-2}$ & --- & $1.949\times10^{-3}$ & --- & $1.441\times10^{-2}$ & --- \\
		128 & $2.828\times10^{-3}$ & $1.002$ & $5.447\times10^{-3}$ & $1.036$ & $9.734\times10^{-4}$ & $1.002$ & $7.106\times10^{-3}$ & $1.020$ \\
		256 & $1.406\times10^{-3}$ & $1.008$ & $2.644\times10^{-3}$ & $1.043$ & $4.838\times10^{-4}$ & $1.008$ & $3.483\times10^{-3}$ & $1.029$ \\
		512 & $6.860\times10^{-4}$ & $1.035$ & $1.249\times10^{-3}$ & $1.082$ & $2.361\times10^{-4}$ & $1.035$ & $1.667\times10^{-3}$ & $1.063$ \\
		1024 & $3.068\times10^{-4}$ & $1.161$ & $5.525\times10^{-4}$ & $1.176$ & $1.056\times10^{-4}$ & $1.161$ & $7.454\times10^{-4}$ & $1.161$ \\
		\midrule

		$N$ & $e_{\nabla\bu}$ & EOC & $e_{\div\bu}$ & EOC & $e_{\mathrm{T}}$ & EOC & $e_{\mathrm{K}}$ & EOC \\
		\midrule
		64 & $1.771\times10^{-2}$ & --- & $1.552\times10^{-2}$ & --- & $3.711\times10^{-4}$ & --- & $2.234\times10^{-5}$ & --- \\
		128 & $8.760\times10^{-3}$ & $1.015$ & $7.625\times10^{-3}$ & $1.025$ & $8.983\times10^{-5}$ & $2.047$ & $5.332\times10^{-6}$ & $2.067$ \\
		256 & $4.343\times10^{-3}$ & $1.012$ & $3.744\times10^{-3}$ & $1.026$ & $2.152\times10^{-5}$ & $2.062$ & $1.257\times10^{-6}$ & $2.084$ \\
		512 & $2.163\times10^{-3}$ & $1.006$ & $1.804\times10^{-3}$ & $1.053$ & $4.913\times10^{-6}$ & $2.131$ & $2.803\times10^{-7}$ & $2.166$ \\
		1024 & $1.106\times10^{-3}$ & $0.968$ & $7.955\times10^{-4}$ & $1.181$ & $9.822\times10^{-7}$ & $2.323$ & $5.339\times10^{-8}$ & $2.392$ \\
		\bottomrule
	\end{tabular*}
\end{table}

\FloatBarrier

\section*{Acknowledgements}
The work of Y.L. was supported by National Natural Science Foundation of China (12571228), Natural Science Foundation of Anhui Province (2408085MA018). The work of M.L.-M. was supported by the Gutenberg Research College and by the Deutsche Forschungsgemeinschaft (DFG, German Research Foundation)--project number 233630050--TRR 146 and project number 525853336--SPP 2410 ``Hyperbolic Balance Laws: Complexity, Scales and Randomness''. She is also grateful to the Mainz Institute of Multiscale Modelling for supporting her research. The work of E.Z. was  supported by the EPSRC Early Career Fellowship no. EP/V000586/1.
C.~Yu acknowledges DFG funding, Project No.~525853336,
SPP 2410 ``Hyperbolic Balance Laws: Complexity, Scales and Randomness''.

\section*{Statements and Declarations}

\paragraph*{Data availability.}
Data sharing is not applicable to this article as no datasets were generated or analyzed
during the current study.

\paragraph*{Conflicts of interest.}
All authors certify that there are no conflicts of interest for this work.

\paragraph*{Publishing licence.}
For the purpose of open access, the author has applied a Creative Commons Attribution (CC BY) licence to any Author Accepted Manuscript version arising from this submission.

\paragraph*{Generative AI use.}
The authors used AI to edit the file, make language corrections, improve English, and assist with \LaTeX{} formatting.
They reviewed all changes and take full responsibility for the final manuscript.


\begin{thebibliography}{99}

	\bibitem{AS03}
	Abgrall, R., Saurel, R.: Discrete equations for physical and numerical compressible
	multiphase mixtures.
	\textit{J. Comput. Phys.} \textbf{186}, 361--396 (2003).

	\bibitem{ACK00}
	Allaire, G., Clerc, S., Kokh, S.: A five-equation model for the numerical simulation of
	interfaces in two-phase flows.
	\textit{C. R. Acad. Sci. Paris S\'er. I Math.} \textbf{331}, 1017--1022 (2000).

	\bibitem{ACK02}
	Allaire, G., Clerc, S., Kokh, S.: A five-equation model for the simulation of interfaces
	between compressible fluids.
	\textit{J. Comput. Phys.} \textbf{181}, 577--616 (2002).

	\bibitem{BN}
	Baer, M.~R., Nunziato, J.~W.: A two-phase mixture theory for the deflagration-to-detonation
	transition (DDT) in reactive granular materials.
	\textit{Int. J. Multiphase Flow} \textbf{12}, 861--889 (1986).

	\bibitem{Bouchut}
	Bouchut, F., Brenier, Y., Cortes, J., Ripoll, J.-F.: A hierarchy of models for two-phase flows.
	\textit{J. Nonlinear Sci.} \textbf{10}, 639--660 (2000).

	\bibitem{BK03}
	van Brummelen, E. H., Koren, B.: {A pressure-invariant conservative Godunov-type method for barotropic two-fluid flows}.
	\textit{J. Comput. Phys.} \textbf{185}, 289--308, (2003).

	\bibitem{BBL23}
	Bresch, D., Burtea, C., Lagouti\`ere, F.: Mathematical justification of a compressible
	bi-fluid system with different pressure laws: A semi-discrete approach and numerical illustrations.
	\textit{J. Comput. Phys.} \textbf{490}, Paper No.~112259, 39~pp. (2023).

	\bibitem{BDGGH18}
	Bresch, D., Desjardins, B., Ghidaglia, J.-M., Grenier, E., Hillairet, M.:
	Multi-fluid models including compressible fluids.
	In \textit{Handbook of Mathematical Analysis in Mechanics of Viscous Fluids},
	edited by Y.~Giga and A.~Novotn\'y, pp.~2927--2978. Springer, Cham (2018).

	\bibitem{BH19}
	Bresch, D., Hillairet, M.:
	A compressible multifluid system with new physical relaxation terms.
	\textit{Ann. Sci. \'Ec. Norm. Sup\'er. (4)} \textbf{52}, 255--295, (2019).

	\bibitem{BMZ19}
	Bresch, D., Mucha, P.~B., Zatorska, E.: Finite-energy solutions for compressible two-fluid
	Stokes system.
	\textit{Arch. Ration. Mech. Anal.} \textbf{232}, 987--1029 (2019).

	\bibitem{Br-vulcano}
	Bresch, D., Narbona-Reina, G., Burgisser, A., Collombet, M.: Mathematical topics in
	compressible flows from single-phase systems to two-phase averaged systems.
	\textit{Stud. Appl. Math.} \textbf{153}, Paper No.~{e12739} (2024).

	\bibitem{BZ26}
	Burtea, C., Zatorska, E.:
	The one-velocity Baer--Nunziato system as a weak limit of solutions to a compressible two-fluid system.
	Preprint, {arXiv:2611.32601} (2026).

	\bibitem{CPZ26}
	Chaudhuri, N., Pokorn\'y, M., Zatorska, E.: Dissipative measure-valued solutions and
	weak--strong uniqueness for a viscous Baer--Nunziato system with pressure relaxation.
	Preprint, {arXiv:2608.13348v1} (2026).

	\bibitem{DP99}
	Drew, D.~A., Passman, S.~L.: \textit{Theory of Multicomponent Fluids}.
	Applied Mathematical Sciences, vol.~135. Springer, New York (1999).

	\bibitem{Evje1}
	Evje, S., Karlsen, K.~H.: Global existence of weak solutions for a viscous two-phase model.
	\textit{J. Differential Equations} \textbf{245}, 2660--2703 (2008).

	\bibitem{feireisl2021numerical}
	Feireisl, E., Luk\'a\v{c}ov\'a-Medvi\softd ov\'a, M., Mizerov\'a, H., She, B.:
	\textit{Numerical Analysis of Compressible Fluid Flows}.
	MS\&A -- Modeling, Simulation and Applications, vol.~20. Springer, Cham (2021).

	\bibitem{FJN12}
	Feireisl, E., Jin, B. J.,  Novotn\'y, A.:
	{Relative entropies, suitable weak solutions, and weak--strong uniqueness for the compressible Navier--Stokes system}.
	\textit{J. Math. Fluid Mech.} \textbf{14}, 717--730, (2012).

	\bibitem{FLMS19}
	Feireisl, E., Luk\'a\v{c}ov\'a-Medvi\softd ov\'a, M.,  Mizerov\'a, H., She, B.: {Convergence of a finite volume scheme for the compressible Navier--Stokes system}.
	\textit{ESAIM Math. Model. Numer. Anal.} \textbf{53}, 1957--1979, (2019).

	\bibitem{FLS23}
	Feireisl, E., Luk\'a\v{c}ov\'a-Medvi\softd ov\'a, M., She, B.: Improved error estimates for the finite volume and the MAC schemes for the compressible Navier--Stokes system.
	\textit{Numer. Math.} \textbf{153}, 493--529, (2023).

	\bibitem{GHMN16}
	Gallou\"et, T.,  Herbin, R.,  Maltese, D.,  Novotn\'y, A.: {Error estimates for a numerical approximation to the compressible barotropic Navier--Stokes equations}.
	\textit{IMA J. Numer. Anal.} \textbf{36}, 543--592, (2016).

	\bibitem{G99}
	Giovangigli, V.: \textit{Multicomponent Flow Modeling}.
	Modeling and Simulation in Science, Engineering and Technology. Birkh\"auser, Boston (1999).

	\bibitem{GVV13}
	Grenier, N., Vila,  J.-P.,  Villedieu, P.:
	{An accurate low-Mach scheme for a compressible two-fluid model applied to free-surface flows}.
	\textit{J. Comput. Phys.} \textbf{252}, 1--19, (2013).

	\bibitem{IsHi}
	Ishii, M., Hibiki, T.: \textit{Thermo-fluid Dynamics of Two-Phase Flow}.
	Springer, New York (2006).

	\bibitem{JKNN}
	Jin, B., Kwon, Y.-S., Ne\v{c}asov\'a, \v{S}., Novotn\'y, A.:
	Existence and stability of dissipative turbulent solutions to a simple bi-fluid model
	of compressible fluids.
	\textit{J. Elliptic Parabol. Equ.} \textbf{7},
	{537--570} (2021).

	\bibitem{JN19}
	Jin, B.~J., Novotn\'y, A.: Weak--strong uniqueness for a bi-fluid model for a mixture of
	non-interacting compressible fluids.
	\textit{J. Differential Equations} \textbf{268}, 204--238 (2019).

	\bibitem{KaNec26}
	Kalousek, M., Ne\v{c}asov\'a, \v{S}.: On existence of weak solutions to a
	Baer--Nunziato type system.
	\textit{J. Differential Equations} \textbf{452}, Paper No.~113804, 88~pp. (2026).

	\bibitem{KKNN}
	Kra\v{c}mar, S., Kwon, Y.-S., Ne\v{c}asov\'a, \v{S}., Novotn\'y, A.:
	Weak solutions for a bifluid model for a mixture of two compressible noninteracting
	fluids with general boundary data.
	\textit{SIAM J. Math. Anal.} \textbf{54}, 818--871 (2022).

	\bibitem{Kapila01}
	Kapila, A. K.,  Menikoff, R., Bdzil, J. B.,  Son, S. F. and Stewart, D. S.:
	Two-phase modeling of deflagration-to-detonation transition in granular materials: Reduced equations. \textit{Phys. Fluids} \textbf{13}, 3002--3024, (2001).

	\bibitem{KNC20}
	Kwon, Y.-S., Novotn\'y, A., Arthur Cheng, C.~H.: On weak solutions to a dissipative
	Baer--Nunziato-type system for a mixture of two compressible heat conducting gases.
	\textit{Math. Models Methods Appl. Sci.} \textbf{30}, 1517--1553 (2020).

	\bibitem{lebot2026low}
	Lebot, C.: Low-Mach-number limit of a compressible two-phase flow system with algebraic closure.
	Preprint,{arXiv:2602.23189v3} (2026).

	\bibitem{LLZ26}
	Li, Y., Luk\'a\v{c}ov\'a-Medvi\softd ov\'a, M., Zatorska, E.: Low Mach number limit
	and convergence rates for a compressible two-fluid model with algebraic pressure closure.
	\textit{J. Differential Equations} \textbf{485}, Paper No.~114788, 36~pp. (2026).

	\bibitem{LLPZ26}
	Li, Y., Luk\'a\v{c}ov\'a-Medvi\softd ov\'a, M., Pokorn\'y, M., Zatorska, E.:
	Weak--strong uniqueness for bi-fluid compressible system with algebraic closure.
	Preprint, {arXiv:2602.15970v2} (2026).

	\bibitem{LOT20}
	Li, Z.,  Oger, G., Le Touz\'e, D.:
	{A finite volume WENO scheme for immiscible inviscid two-phase flows}.
	\textit{J. Comput. Phys.} \textbf{418}, 109601, (2020).

	\bibitem{LiShe}
	Li, Y., She, B.: A numerical approach for the existence of dissipative weak solutions
	to a compressible two-fluid model.
	\textit{J. Math. Fluid Mech.} \textbf{24},
	Paper No.~{78}, 17~pp. (2022).

	\bibitem{LiZa}
	Li, Y., Zatorska, E.: On weak solutions to the compressible inviscid two-fluid model.
	\textit{J. Differential Equations} \textbf{299}, 33--50 (2021).

	\bibitem{LSZ1}
	Li, Y., Sun, Y., Zatorska, E.: Large time behavior for a compressible two-fluid model
	with algebraic pressure closure and large initial data.
	\textit{Nonlinearity} \textbf{33}, 4075--4094 (2020).

	\bibitem{LZ22}
	Li, Y., Zatorska, E.: Remarks on weak--strong uniqueness for two-fluid model.
	In \textit{Geometric Potential Analysis}, edited by M.~Milman, J.~Xiao and B.~Zegarlinski,
	pp. {281--290}. De Gruyter, Berlin/Boston (2022).

	\bibitem{Novotny19}
	Novotn\'y, A.: Weak solutions for a bi-fluid model for a mixture of two compressible
	non interacting fluids.
	\textit{Sci. China Math.} \textbf{63}, 2399--2414 (2020).

	\bibitem{LuShYu22}
	Luk\'a\v{c}ov\'a-Medvi\softd ov\'a, M., She, B., Yuan, Y.: Error estimates of the Godunov method
	for the multidimensional compressible Euler system.
	\textit{J. Sci. Comput.} \textbf{91}, 71 (2022).

	\bibitem{NM20}
	Novotn\'y, A., Pokorn\'y, M.: Weak solutions for some compressible multicomponent fluid models.
	\textit{Arch. Ration. Mech. Anal.} \textbf{235}, 355--403 (2020).

	\bibitem{PBM23}
	Panchal, A., Bryngelson, S.~H., Menon, S.: A seven-equation diffused interface method
	for resolved multiphase flows.
	\textit{J. Comput. Phys.} \textbf{475},
	Paper No.~{111870} (2023).

	\bibitem{piasecki2022maximal}
	Piasecki, T., Zatorska, E.: Maximal regularity for compressible two-fluid system.
	\textit{J. Math. Fluid Mech.} \textbf{24}, Paper No.~39, 23~pp. (2022).

	\bibitem{TRD22}
	Thein, F.,  Romenski, E., Dumbser, M.:
	{Exact and numerical solutions of the Riemann problem for a conservative model of compressible two-phase flows}.
	\emph{J. Sci. Comput.}, \textbf{93}, article~83, (2022).

	\bibitem{VaWeYu}
	Vasseur, A., Wen, H., Yu, C.: Global weak solution to the viscous two-fluid model
	with finite energy.
	\textit{J. Math. Pures Appl.} \textbf{125}, 247--282 (2019).

	\bibitem{VZ26}
	Vasseur, A. F.,  Zatorska, E.: Stability of measurable equilibria for compressible two-fluid systems.
	Preprint, {arXiv:2612.04248} (2026).

	\bibitem{Wen}
	Wen, H.: On global solutions to a viscous compressible two-fluid model with
	unconstrained transition to single-phase flow in three dimensions.
	\textit{Calc. Var. Partial Differential Equations} \textbf{60}, Paper No.~158 (2021).

	\bibitem{YaoZhZhu10}
	Yao, L., Zhang, T., Zhu, C.: Existence and asymptotic behavior of global weak solutions
	to a 2D viscous liquid-gas two-phase flow model.
	\textit{SIAM J. Math. Anal.} \textbf{42}, 1874--1897 (2010).

	\bibitem{YaoZhu12}
	Yao, L., Zhu, C., Zi, R.: Incompressible limit of viscous liquid-gas two-phase flow model.
	\textit{SIAM J. Math. Anal.} \textbf{44}, 3324--3345 (2012).

\end{thebibliography}
\end{document}